\documentclass[11pt]{amsart}
\usepackage[T1]{fontenc}
\usepackage{lmodern}
\usepackage{amsmath,amssymb,amsthm,mathtools}
\usepackage{microtype}
\usepackage{cite}
\usepackage[colorlinks=true,linkcolor=black,citecolor=black,urlcolor=blue]{hyperref}
\hypersetup{pdftitle={Endpoint estimates for spherical variation operators}}
\usepackage{enumitem}
\usepackage{graphicx}
\usepackage{tikz}
\usetikzlibrary{arrows.meta}
\definecolor{cstrong}{RGB}{30,70,150}
\definecolor{crs}{RGB}{200,90,20}
\definecolor{crw}{RGB}{150,150,150}
\definecolor{cnew}{RGB}{190,20,60}
\allowdisplaybreaks[2]
\newtheorem{theorem}{Theorem}[section]
\newtheorem{proposition}[theorem]{Proposition}
\newtheorem{lemma}[theorem]{Lemma}
\newtheorem{corollary}[theorem]{Corollary}
\theoremstyle{remark}
\newtheorem{remark}[theorem]{Remark}

\numberwithin{equation}{section}
\newcommand{\R}{\mathbb{R}}
\newcommand{\Z}{\mathbb{Z}}
\DeclareMathOperator{\supp}{supp}
\newcommand{\sphere}{\mathbb{S}^{d-1}}
\newcommand{\loc}{\mathrm{loc}}
\newcommand{\glob}{\mathrm{glob}}
\newcommand{\ind}{\mathbf 1}
\newcommand{\D}{\mathcal D}
\newcommand{\eps}{\varepsilon}
\newcommand{\Vrho}{V_{\mkern-2mu\varrho}}
\newcommand{\itm}[1]{\textup{(\textbf{#1})}}
\newcommand{\hyp}[1]{\hyperref[hyp:#1]{\textup{(#1)}}}
\title[Endpoint estimates for spherical variation operators]{Endpoint estimates for spherical\\ variation operators}
\author{Sanghyuk Lee}
\address{Department of Mathematical Sciences and RIM, Seoul National
University, Seoul 08826, Republic of Korea}
\email{shklee@snu.ac.kr}
\author{Seunghwan Lee}
\address{Department of Mathematical Sciences, Seoul National University,
Seoul 08826, Republic of Korea}
\email{swlee6720@snu.ac.kr}
\author{Feng Zhang}
\address{Department of Mathematics Education, Jeonbuk National
University, Jeonju 54896, Republic of Korea}
\email{fengzhang@jbnu.ac.kr}
\author{Shuijiang Zhao}
\address{Research Institute of Mathematics, Seoul National University,
Seoul 08826, Republic of Korea}
\email{shuijiangzhao25@snu.ac.kr}
\makeatletter
\def\@captionheadfont{\small\scshape}
\def\@captionfont{\normalfont\small}
\makeatother
\makeatletter
\@ifundefined{subjclassname@2020}{%
  \@namedef{subjclassname@2020}{\textup{2020} Mathematics Subject Classification}%
}{}
\makeatother
\begin{document}
\begin{abstract}
We study the $\varrho$-variation operator $\Vrho A$ of the spherical
averages $A_tf$, $1\le t\le2$, on $\R^d$. It dominates the local spherical
maximal function, whose $L^p\to L^q$ bounds were recently completed by Lee
and Zhao, and our estimates for $\Vrho A$ refine these bounds at the
vertices $Q_3$ and $Q_4$ defined below. For $\varrho>d/(d-1)$, the $L^p\to L^q$ bounds of $\Vrho A$ were
determined by Beltran, Oberlin, Roncal, Seeger and Stovall up to the
boundary of its type set. For $d\ge3$, in the $(1/p,1/q)$-plane, only
restricted weak type of $\Vrho A$ was known at the vertices $Q_3=((d-1)/d,1/d)$ and, for
$\varrho>(d^2+1)/(d(d-1))$, $Q_4=(d(d-1)/(d^2+1),(d-1)/(d^2+1))$. At $Q_3$
we determine exactly which Lorentz space estimates hold; in particular, the
local spherical maximal function is of restricted strong type at $Q_3$,
which answers a question of Beltran et al. At $Q_4$ we prove the optimal
restricted Lorentz estimate, and strong type for $\varrho\ge2$. In the
plane, where no endpoint estimate for $\Vrho A$ was known at
$Q_4$, we obtain both for $\varrho>14/3$.
The proofs combine a summation lemma for Littlewood--Paley pieces, in which
the $L^1\to L^\infty$ bound is replaced by a localized bound on cubes, with
an extension of the bilinear method of Lee and Zhao to variation norms.
\end{abstract}
\maketitle

\section{Introduction}\label{sec:introduction}
\subsection{The local spherical maximal function}
Let $d\ge2$, let $\sigma$ be the normalized surface measure on the unit
sphere $\sphere\subset\R^d$, and consider the local spherical maximal
function
\[
 M_{\loc}f(x)=\sup_{1\le t\le2}|A_tf(x)|,
\]
where $A_tf(x)=\int_{\sphere}f(x-t\omega)\,d\sigma(\omega)$ is the spherical
average of radius $t$.
Stein \cite{Stein1976} proved that the global maximal function
$M_{\glob}f=\sup_{t>0}|A_tf|$ is bounded on $L^p(\R^d)$, $d\ge3$, if and only if
$p>p_c:=\frac d{d-1}$. The remaining case $d=2$, where $p_c=2$, was settled
by Bourgain \cite{Bourgain1986}. In what follows,
unless stated otherwise, we assume $d\ge3$.

Let
\[
 Q_1=(0,0),\quad
 Q_2=\Bigl(\frac1{p_c},\frac1{p_c}\Bigr),\quad
 Q_3=\Bigl(\frac1{p_c},\frac1d\Bigr),\quad
 Q_4=\Bigl(\frac1{p_4},\frac1{q_4}\Bigr),
\]
where $p_4=\frac{d^2+1}{d(d-1)}$ and $q_4=\frac{d^2+1}{d-1}$. Besides the
case $p=q$ above, Schlag \cite{Schlag1997} ($d=2$) and Schlag--Sogge
\cite{SchlagSogge1997} ($d\ge3$) showed that $M_{\loc}$ is bounded from
$L^p$ to $L^q$ when $(1/p,1/q)$ lies in the interior of the
quadrilateral $Q_1Q_2Q_3Q_4$ (a triangle if $d=2$, since then $Q_2=Q_3$),
and unbounded outside its closure.

We use the Lorentz spaces $L^{p,r}$, with the quasi-norm defined in
\eqref{eq:lorentz}. For $(1/p,1/q)$ in $[0,1]^2$, an operator
is of restricted weak type $(p,q)$ if it maps $L^{p,1}$ to $L^{q,\infty}$, and
of restricted strong type $(p,q)$ if it maps $L^{p,1}$ to $L^q$; we also speak
of these properties at the point $(1/p,1/q)$.

On the boundary, Bourgain \cite{Bourgain} proved restricted weak type at $Q_2$ for the
global maximal function, and Lee
\cite[Theorem~1.4]{Lee} showed that $M_{\loc}$ is of restricted weak type at $Q_3$ and $Q_4$. Strong type fails on the
critical segment $[Q_2,Q_3]$, where $p=p_c$
\cite[Proposition~3.5 and Theorem~4.3]{HamKahLeeLi}, and Lee and Zhao
\cite{LeeZhao} recently proved strong type at $Q_4$ for all $d\ge2$. This
completes the determination of the $L^p\to L^q$ bounds for $M_{\loc}$: for
$d\ge2$ and $1\le p,q\le\infty$, $M_{\loc}$ is bounded from $L^p$ to $L^q$ if
and only if $(1/p,1/q)$ lies in the closed quadrilateral $Q_1Q_2Q_3Q_4$ but
not on $[Q_2,Q_3]$ \cite[Corollary~1.2]{LeeZhao}.

\subsection{Variation operators}\label{sec:variation-intro}
For $1\le\varrho<\infty$, the
$\varrho$-variation operator of the averages $A_t$ is defined by
\[
 \Vrho Af(x)=\Vrho\bigl(t\mapsto A_tf(x)\bigr),
\]
where, for a function $a$ on $I=[1,2]$,
\[
 \Vrho(a)=\sup_{N\ge1}\sup_{1\le t_0<\dots<t_N\le2}
 \Bigl(\sum_{i=0}^{N-1}|a(t_{i+1})-a(t_i)|^\varrho\Bigr)^{1/\varrho}.
\]
Since $\sup_{t\in I}|a(t)|\le|a(1)|+\Vrho(a)$, we have
$M_{\loc}f\le|A_1f|+\Vrho Af$; thus an estimate for $\Vrho A$
gives the same estimate for $M_{\loc}$ whenever $A_1$ satisfies it.

Variational inequalities imply pointwise convergence for families of operators and strengthen maximal estimates. They have therefore been extensively studied in probability theory, ergodic theory, and harmonic analysis; see, for example, \cite{Lep,PX,Bou,BORSS,CJRW1,CJRW2,GRY,JSW,OSTTW,BMSW,MST,MSZ1,MSZ2,MSZ3} and the references therein.

Beltran, Oberlin, Roncal, Seeger and Stovall \cite[Theorems~1.2
and~1.4]{BORSS} determined, for $\varrho>p_c$, the $L^p\to L^q$
boundedness of $\Vrho A$ up to the boundary of its type set, the closure of the set of $(1/p,1/q)$ for which $\Vrho A$ is bounded from $L^p$ to $L^q$. For
$\varrho>p_4$ the type set is a pentagon with vertices $Q_2$, $Q_3$, $Q_4$
and two further vertices depending on $\varrho$; for $p_c<\varrho\le p_4$,
$Q_4$ is replaced by another vertex, and $Q_3$ remains a vertex. They proved restricted strong type on $[Q_2,Q_3)$,
restricted weak type at $Q_3$ for $\varrho>p_c$ and at $Q_4$ for $\varrho>p_4$,
and the failure of strong type on $[Q_2,Q_3]$. They wrote
\cite[p.~462]{BORSS}: \emph{``We leave open what exactly happens at the points
$Q_3$ and $Q_4$; it is not even known whether the local maximal function is
of restricted strong type at $Q_3$ and whether it is any better than
restricted weak type at $Q_4$.'' }

The question at $Q_4$ for the maximal
function has since been answered by Lee and Zhao \cite{LeeZhao}, while the question at
$Q_3$ for the maximal function and the behavior of $\Vrho A$ at both
vertices remained open. In this paper we consider endpoint estimates for
$\Vrho A$ only at the vertices of the region where the local maximal function
$M_{\loc}$ is bounded: the vertex $Q_3$ for $\varrho>p_c$ and the vertex $Q_4$
for $\varrho>p_4$. Sections~\ref{sec:Q3} and~\ref{sec:Q4intro} concern
$d\ge3$, and Section~\ref{sec:planar-intro} concerns the plane, where
$Q_2=Q_3$ and only $Q_4=(\frac25,\frac15)$ is considered. For smaller
$\varrho$ the type set of $\Vrho A$ has further vertices, whose positions
depend on $\varrho$; the endpoint estimates there seem to require new
techniques, and we discuss them in Section~\ref{sec:open}.

\subsection{The vertex \texorpdfstring{$Q_3$}{Q3}}\label{sec:Q3}
Since $\Vrho A$ is not of strong type at $Q_3$, the natural estimates at $Q_3$
are of the form $L^{p_c,r}\to L^{d,s}$. The following proposition restricts
the possible indices.

\begin{proposition}\label{cor:variation}
Let $d\ge3$ and $1\le r,s\le\infty$, and let $T$ be $M_{\loc}$ or $\Vrho A$
with $\varrho\ge1$.
The estimate $\|Tf\|_{L^{d,s}}\lesssim\|f\|_{L^{p_c,r}}$ for
$f\in C_c^\infty(\R^d)$ fails if $r=1$ and $1\le s<p_c$, and if $r>1$ and
$1\le s\le\infty$.
\end{proposition}

Thus the input space must be $L^{p_c,1}$ and the target index must satisfy
$s\ge p_c$. Our first main result gives the target index $p_c$.

\begin{theorem}\label{thm:variation}
Let $d\ge3$ and $\varrho>p_c$. Then
\[
 \|\Vrho Af\|_{L^{d,p_c}(\R^d)}\lesssim\|f\|_{L^{p_c,1}(\R^d)}.
\]
\end{theorem}

Since $L^{d,p_c}\subset L^d$, Theorem~\ref{thm:variation} gives restricted
strong type at $Q_3$. It improves the restricted weak-type estimate at $Q_3$ mentioned above and covers the full range
$\varrho>p_c$. Together with Proposition~\ref{cor:variation},
it determines both Lorentz indices at $Q_3$: for $1\le r,s\le\infty$ and $\varrho>p_c$,
\begin{equation}\label{eq:Q3char}
 \Vrho A:L^{p_c,r}\to L^{d,s}\ \text{is bounded}
 \quad\Longleftrightarrow\quad r=1\ \text{and}\ s\ge p_c .
\end{equation}

Since $M_{\loc}f\le|A_1f|+\Vrho Af$ and $A_1$ maps $L^{p_c,1}$ to
$L^{d,1}\subset L^{d,p_c}$ (Lemma~\ref{lem:A1}),
Theorem~\ref{thm:variation} and Proposition~\ref{cor:variation} give the
following.

\begin{corollary}\label{cor:maximal}
Let $d\ge3$. Then \eqref{eq:Q3char} holds with $M_{\loc}$ in place of
$\Vrho A$. In particular, $M_{\loc}$ is bounded from $L^{p_c,1}$ to
$L^{d,p_c}$.
\end{corollary}

This gives restricted strong type of $M_{\loc}$ at $Q_3$, which answers the
question quoted above, and improves Lee's estimate
$L^{p_c,1}\to L^{d,\infty}$ \cite[Theorem~1.4]{Lee} to the optimal Lorentz space.

\subsection{The vertex \texorpdfstring{$Q_4$}{Q4}}\label{sec:Q4intro}
The situation at $Q_4$ differs from that at $Q_3$. The point $Q_4$ is a
vertex of the type set of $\Vrho A$ only for $\varrho>p_4$, where
restricted weak type was known, and the
maximal function is of strong type at $Q_4$ \cite{LeeZhao}. Thus strong type
of $\Vrho A$ at $Q_4$ is not ruled out. We obtain the optimal restricted
Lorentz estimate for all $\varrho>p_4$, and strong type for
$\varrho\ge2$.

\begin{theorem}\label{thm:Q4}
Let $d\ge3$.
\begin{enumerate}[label=\itm{\alph*},leftmargin=2.5em,itemsep=2pt]
\item If $\varrho>p_4$, then
 \[
 \|\Vrho Af\|_{L^{q_4,p_4}(\R^d)}\lesssim\|f\|_{L^{p_4,1}(\R^d)}.
 \]
\item If $\varrho\ge2$, then
 \[
 \|\Vrho Af\|_{L^{q_4}(\R^d)}\lesssim\|f\|_{L^{p_4}(\R^d)}.
 \]
\end{enumerate}
\end{theorem}

Part \itm{a} improves the known restricted weak-type estimate at $Q_4$, since $L^{q_4,p_4}\subset L^{q_4}$. Part
\itm{b} gives strong type for $\varrho\ge2$; since $p_4<2$, this leaves the
range $p_4<\varrho<2$, where only the estimate \itm{a} is known.

Since $A_1$ maps $L^{p_4,1}$ to $L^{q_4,1}\subset L^{q_4,p_4}$
(Lemma~\ref{lem:A1}), part \itm{a} also gives $M_{\loc}:L^{p_4,1}\to L^{q_4,p_4}$.
This is not implied by the strong-type estimate $L^{p_4}\to L^{q_4}$ of
\cite{LeeZhao}, since $p_4<q_4$ and hence $L^{q_4,p_4}$ is strictly smaller
than $L^{q_4}$. Part \itm{b} recovers the Lee--Zhao estimate for $d\ge3$.
However, the proof is not independent,
since we use the bilinear estimates of \cite{LeeZhao}.

The target space in part \itm{a} is optimal for both $\Vrho A$ and $M_{\loc}$; this also holds for $d=2$.

\begin{proposition}\label{prop:Q4sharp}
Let $d\ge2$, $1\le s\le\infty$, and let $T$ be $M_{\loc}$ or $\Vrho A$ with
$\varrho\ge1$. If $\|Tf\|_{L^{q_4,s}}\lesssim\|f\|_{L^{p_4,1}}$ for
$f\in C_c^\infty(\R^d)$, then $s\ge p_4$.
\end{proposition}

Unlike Proposition~\ref{cor:variation}, Proposition~\ref{prop:Q4sharp} fixes
the input space $L^{p_4,1}$; no example is known that forces the input
index to be $1$ at $Q_4$ (Proposition~\ref{prop:rles} and Problem~\ref{prob:source}
in Section~\ref{sec:open}).

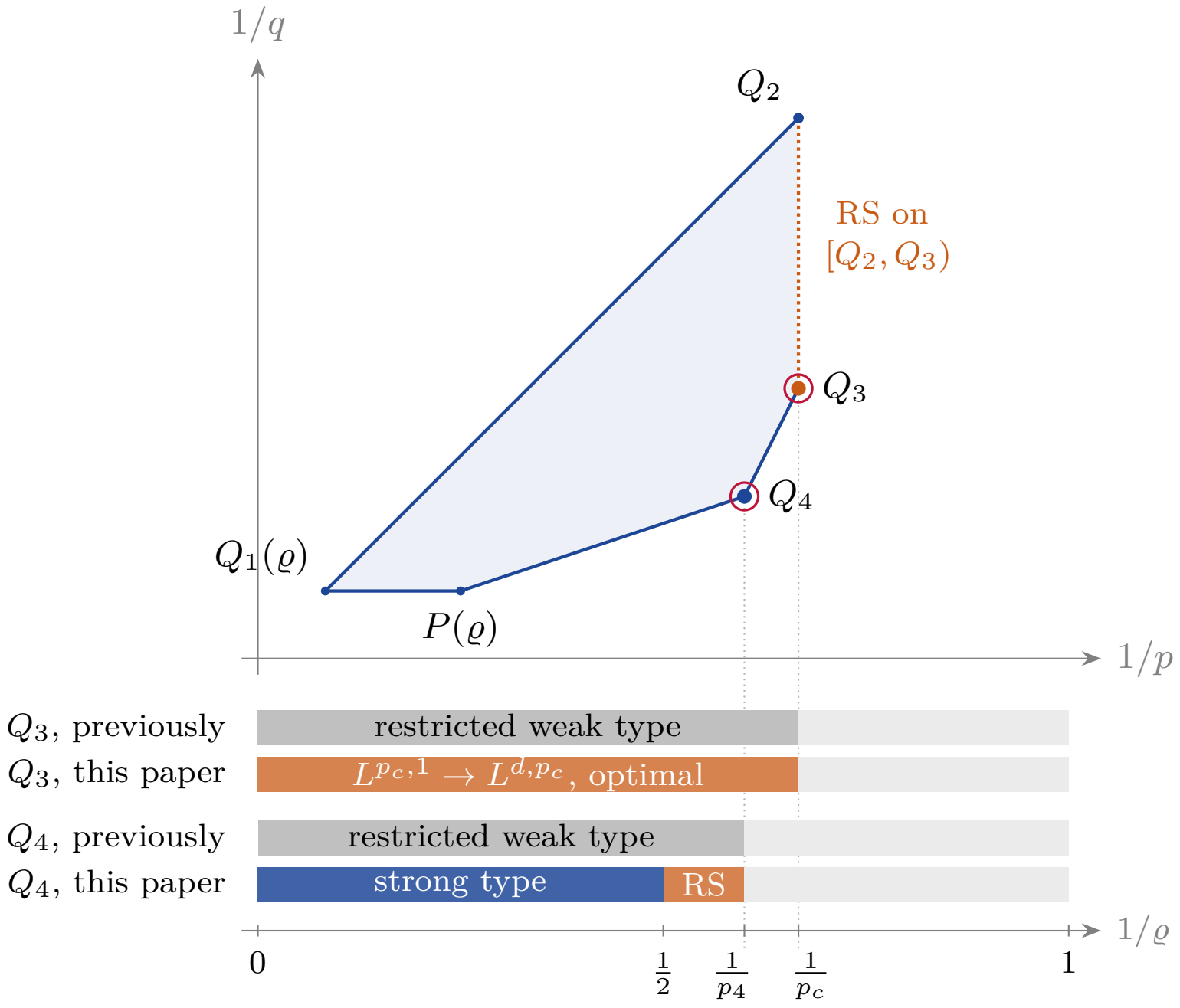
\begin{figure}[!htbp]
\centering
\begin{tikzpicture}[>=Stealth,font=\footnotesize]
\begin{scope}[x=7cm,y=7cm]
 \coordinate (P) at (0.25,0.0833);
 \coordinate (Qa) at (0.0833,0.0833);
 \coordinate (Qb) at (0.6667,0.6667);
 \coordinate (Qc) at (0.6667,0.3333);
 \coordinate (Qd) at (0.6,0.2);
 \fill[cstrong!8] (Qa)--(Qb)--(Qc)--(Qd)--(P)--cycle;
 \draw[->,gray] (-0.02,0)--(1.04,0) node[right]{$1/p$};
 \draw[->,gray] (0,-0.02)--(0,0.74) node[above]{$1/q$};
 \draw[gray!60,densely dotted] (Qc)--(0.6667,-0.36);
 \draw[gray!60,densely dotted] (Qd)--(0.6,-0.36);
 \draw[cstrong,thick] (Qb)--(Qa)--(P)--(Qd)--(Qc);
 \draw[crs,thick,densely dotted] (Qb)--(Qc);
 \fill[cstrong] (Qb) circle(1.3pt);
 \fill[cstrong] (P) circle(1.1pt); \fill[cstrong] (Qa) circle(1.1pt);
 \fill[crs] (Qc) circle(1.8pt);
 \fill[cstrong] (Qd) circle(1.8pt);
 \draw[cnew,semithick] (Qc) circle(3.4pt);
 \draw[cnew,semithick] (Qd) circle(3.4pt);
 \node[above left] at (Qb){$Q_2$};
 \node[right=2pt] at (Qc){$Q_3$};
 \node[right=2pt] at (Qd){$Q_4$};
 \node[below=1pt] at (P){$P(\varrho)$};
 \node[above left] at (Qa){$Q_1(\varrho)$};
 \node[crs,left,align=right,font=\scriptsize] at (0.875,0.52){RS on\,\,\,\,\\$[Q_2,Q_3)$};
\end{scope}
\begin{scope}[x=7cm,y=1cm,yshift=-0.75cm,font=\scriptsize]
 \def\bh{0.3}
 \def\ya{0} \def\yb{-0.4} \def\yc{-0.95} \def\yd{-1.35}
 \node[anchor=east] at (-0.02,\ya+0.15){$Q_3$, previously};
 \node[anchor=east] at (-0.02,\yb+0.15){$Q_3$, this paper};
 \node[anchor=east] at (-0.02,\yc+0.15){$Q_4$, previously};
 \node[anchor=east] at (-0.02,\yd+0.15){$Q_4$, this paper};
 \fill[crw!60] (0,\ya) rectangle (0.6667,\ya+\bh);
 \fill[black!8] (0.6667,\ya) rectangle (1,\ya+\bh);
 \node at (0.333,\ya+0.15){restricted weak type};
 \fill[crs!75] (0,\yb) rectangle (0.6667,\yb+\bh);
 \fill[black!8] (0.6667,\yb) rectangle (1,\yb+\bh);
 \node[text=white] at (0.333,\yb+0.15){$L^{p_c,1}\to L^{d,p_c}$, optimal};
 \fill[crw!60] (0,\yc) rectangle (0.6,\yc+\bh);
 \fill[black!8] (0.6,\yc) rectangle (1,\yc+\bh);
 \node at (0.3,\yc+0.15){restricted weak type};
 \fill[cstrong!85] (0,\yd) rectangle (0.5,\yd+\bh);
 \fill[crs!75] (0.5,\yd) rectangle (0.6,\yd+\bh);
 \fill[black!8] (0.6,\yd) rectangle (1,\yd+\bh);
 \node[text=white] at (0.25,\yd+0.15){strong type};
 \node[text=white] at (0.55,\yd+0.15){RS};
 \draw[->,gray] (-0.02,-1.6)--(1.04,-1.6) node[right]{$1/\varrho$};
 \foreach \x in {0,0.5,0.6,0.6667,1}{\draw[gray] (\x,-1.55)--(\x,-1.65);}
 \node[below] at (0,-1.65){$0$};
 \node[below] at (0.5,-1.65){$\frac12$};
 \node[below] at (0.585,-1.65){$\frac1{p_4}$};
 \node[below] at (0.682,-1.65){$\frac1{p_c}$};
 \node[below] at (1,-1.65){$1$};
\end{scope}
\end{tikzpicture}
\caption{Top: the type set of $\Vrho A$
for $d=3$, $\varrho=4$, with the vertices
$P(\varrho)=(\frac1\varrho,\frac1{\varrho d})$ and
$Q_1(\varrho)=(\frac1{\varrho d},\frac1{\varrho d})$; the circled vertices are settled by
Theorems~\ref{thm:variation} and~\ref{thm:Q4}. Bottom: the status at $Q_3$ and $Q_4$ as a
function of $1/\varrho$ for $d=3$, as previously known and as obtained in
this paper, on the same
horizontal scale; the status changes at $1/\varrho=1/p_c$ and $1/\varrho=1/p_4$,
the first coordinates of $Q_3$ and $Q_4$ (grey: the vertex is not in the type
set; RS: restricted strong type, with the optimal target $L^{q_4,p_4}$).
The estimate $L^{p_4,1}\to L^{q_4,p_4}$ also holds for $\varrho\ge2$.}
\label{fig:variation}
\end{figure}

Figure~\ref{fig:variation} shows the type set of $\Vrho A$ and the status at $Q_3$ and $Q_4$ for $d=3$.

\subsection{The planar case}\label{sec:planar-intro}
Let $d=2$. Then $Q_2=Q_3=(\frac12,\frac12)$, where even the local maximal function
fails to be of restricted weak type \cite[Proposition~1.13]{STW}, and
$Q_4=(\frac25,\frac15)$. By \cite[Theorem~1.6]{BORSS} and \cite[Theorem~1.1]{BCRS}, $\Vrho A$ is not
bounded from $L^p$ to $L^q$ for any $p,q$ if $\varrho\le2$, and for $\varrho>2$ it
is bounded on the interior of a quadrilateral that has a vertex at $Q_2$ and
an edge on the diagonal, and on the interior of that edge; $Q_4$ is a vertex of this
quadrilateral for $\varrho>\frac52$, and
lies outside it for $2<\varrho<\frac52$. No endpoint estimate at the vertices
was known.

\begin{theorem}\label{thm:planar}
Let $d=2$ and $\varrho>\frac{14}3$.
\begin{enumerate}[label=\itm{\alph*},leftmargin=2.5em,itemsep=2pt]
\item $\|\Vrho Af\|_{L^5(\R^2)}\lesssim\|f\|_{L^{5/2}(\R^2)}$.
\item $\|\Vrho Af\|_{L^{5,5/2}(\R^2)}\lesssim\|f\|_{L^{5/2,1}(\R^2)}$.
\end{enumerate}
\end{theorem}

The threshold $\frac{14}3$ comes from the range $q>\frac{14}3$ of the
local smoothing estimate without $\varepsilon$-loss in \cite[Proposition~1.2]{Lee}, which we use for single frequency pieces.
By Proposition~\ref{prop:Q4sharp}, the target space in part \itm{b} is
optimal. Both parts also hold for
$M_{\loc}$; for part \itm{a}, this recovers the Lee--Zhao estimate in the
plane.

\subsection{The critical segment}
As at $Q_3$ (Proposition~\ref{cor:variation}), the input space must be
$L^{p_c,1}$ on the whole critical segment $[Q_2,Q_3]$
(Lemma~\ref{lem:singular} below), and the remaining question is the output
Lorentz index. Having treated $Q_3$ in Section~\ref{sec:Q3}, we
record the answer on the whole segment, for the
maximal function and for the variation operators.

\begin{proposition}\label{prop:segment}
Let $d\ge3$ and $1\le r,s\le\infty$, and let $T$ be either $M_{\loc}$ or
$\Vrho A$ with $\varrho>p_c$.
\begin{enumerate}[label=\itm{\alph*},leftmargin=2.5em,itemsep=2pt]
\item $T$ is bounded from $L^{p_c,r}$ to $L^{p_c,s}$ if and only if $r=1$ and
 $s\ge p_c$.
\item If $p_c<q<d$, then $T$ is bounded from $L^{p_c,r}$ to $L^{q,s}$ if and only if
 $r=1$.
\item $T$ is bounded from $L^{p_c,r}$ to $L^{d,s}$ if and only if $r=1$ and $s\ge p_c$.
\end{enumerate}
\end{proposition}

The necessity of $r=1$ in each part follows from Lemma~\ref{lem:singular} below, taken from \cite[Proposition~3.5]{HamKahLeeLi}. The sufficiency in \itm{a} for $M_{\loc}$ follows from Lee's estimate at $Q_3$ \cite[Theorem~1.4]{Lee} by localization to unit cubes, and for $\Vrho A$ it is the restricted strong-type estimate at $Q_2$ in \cite[Theorems~1.2(iii) and~1.4(iii)]{BORSS}; restricted strong type of $M_{\loc}$ at $Q_2$ is also noted there. What is new is the optimality of the output index $p_c$. The sufficiency in \itm{b} follows by interpolation between the estimates at the two endpoints: for $M_{\loc}$ from Lee's estimate at $Q_3$ and the sufficiency in \itm{a}, and for $\Vrho A$ from the estimate at $Q_2$ above and Theorem~\ref{thm:variation} at $Q_3$. Part \itm{c} follows from \eqref{eq:Q3char} and Corollary~\ref{cor:maximal}. Thus $M_{\loc}$ and $\Vrho A$ satisfy the same Lorentz estimates on the critical segment, and these estimates are completely determined on $[Q_2,Q_3]$.

\begin{remark}\label{rem:global}
For $M_{\glob}$, Bourgain's estimate $L^{p_c,1}\to L^{p_c,\infty}$ \cite{Bourgain} is the
only Lorentz space estimate with input exponent $p_c$: dilation invariance
excludes target exponents other than $p_c$, the decay $|x|^{1-d}$ of the
maximal function of $\ind_{B(0,1)}$ excludes output indices other than
$\infty$, and the input index $1$ is necessary by Lemma~\ref{lem:singular}.
\end{remark}

\subsection{Main ingredients of the proofs}
Theorems~\ref{thm:variation}, \ref{thm:Q4}\itm{a} and~\ref{thm:planar}\itm{b}
rest on a summation lemma for dyadic pieces, Lemma~\ref{lem:block}, which
strengthens Bourgain's interpolation argument \cite{Bourgain} under an additional assumption. Suppose
that the Littlewood--Paley pieces $T_j$ of an operator $T=\sum_jT_j$ satisfy
a bound that grows in $j$ at one point of a line in the $(1/p,1/q)$-plane and
a bound that decays in $j$ at another, for instance the $L^1\to L^\infty(X)$
bound \eqref{eq:blockbourgainpiecesp-1-infty} with norm $O(2^j)$ and the
$L^a\to L^{\tilde q}(X)$ bound \eqref{eq:blockbourgainpiecesp-aq} with norm
$O(2^{-\delta_0j})$. Then Bourgain's argument gives only a restricted
weak-type bound $L^{p,1}\to L^{q,\infty}(X)$ at the point where the two rates
balance, and these two bounds alone do not give more in general
(Appendix~\ref{app:sharp}). Lemma~\ref{lem:block} keeps the decaying bound as
hypothesis \hyp{I} and strengthens the growing bound to hypothesis \hyp{L}: a
restricted weak-type bound at a point of the line, required only for
functions supported on unions of cubes of side length $\Delta$, with the additional
gain $(2^j\Delta)^{-\varepsilon_0}$ (Figure~\ref{fig:segment}). With \hyp{L},
the conclusion improves to $L^{p,1}\to L^{q,p}(X)$, which is stronger than
restricted strong type since $p<q$. In this paper \hyp{L} is used in its
$L^\infty$ form, which strengthens the $L^1\to L^\infty(X)$ bound. We verify
\hyp{I} with the $L^p$-improving estimates for single pieces from \cite{BORSS}
(see also \cite{Lee} for the maximal function),
and \hyp{L} with Lemma~\ref{lem:cubeB}, which rests on the kernel estimates
of Lemma~\ref{lem:kernel}.

The strong-type estimates at $Q_4$ require a different argument. The
hypotheses of Lemma~\ref{lem:block} concern single pieces only, and they
do not in general give an input Lorentz index larger than $1$
(Remark~\ref{rem:blockLs}\textup{(iv)}). We therefore use
Proposition~\ref{prop:X}, which also controls the interaction
of pieces at different frequencies. It has two hypotheses: a bound
\hyp{S} for single pieces at a variation exponent $\varrho_0<\varrho$, and
a bilinear bound \hyp{B} at an exponent $\varrho_1>\varrho$ that decays in
the difference of the two frequencies. Interpolation between them gives a
decaying bilinear bound at $\varrho$, and the sum over frequencies is
estimated through products of $m$ pieces as in
\cite[Lemma~2.3]{LeeZhao}, with $m=2$ for $d\ge3$ and $m=3$ in the plane.
This step uses Minkowski's inequality in $\ell^{\varrho/m}$, so the method
requires $\varrho\ge m$ (Remark~\ref{rem:barrier}). For $d\ge3$, we verify
\hyp{B} with the bilinear argument of \cite{LeeZhao} and \hyp{S} with the
same single-piece estimates in mixed norms; the only restriction is then
$\varrho\ge2$, and we obtain Theorem~\ref{thm:Q4}\itm{b}. In the plane,
\hyp{B} comes from the planar bilinear argument of
\cite[Section~5]{LeeZhao} and \hyp{S} from the local smoothing
estimate without $\varepsilon$-loss of \cite[Proposition~1.2]{Lee}. The latter gives \hyp{S} only for
$\varrho_0>\frac{14}3$, which yields Theorem~\ref{thm:planar}\itm{a} for
$\varrho>\frac{14}3$.

\subsection*{Organization}
Section~\ref{sec:prelim} collects preliminaries, including
Lemmas~\ref{lem:A1} and~\ref{lem:block}. We prove the restricted Lorentz
estimates in Section~\ref{sec:variation} and the strong-type estimates in
Sections~\ref{sec:strongP4}--\ref{sec:planar}: Section~\ref{sec:strongP4}
gives a general scheme, which is applied for $d\ge3$ in
Section~\ref{sec:dge3} and in the plane in Section~\ref{sec:planar}. In
Section~\ref{sec:sharp} we prove the sharpness results, in
Section~\ref{sec:maximal} we treat the estimates on the critical segment $[Q_2,Q_3]$, and in
Section~\ref{sec:open} we discuss open problems. The appendices concern
Proposition~\ref{prop:single}, a summation result based on square
summability, and the sharpness of Proposition~\ref{prop:single} and
Lemma~\ref{lem:block}.

\section{Preliminaries}\label{sec:prelim}
\subsection{Notation}
For $1\le p<\infty$ and $1\le r<\infty$, the Lorentz quasi-norm is given by
\begin{equation}\label{eq:lorentz}
 \|f\|_{L^{p,r}}=\left(\int_0^\infty
       [u^{1/p}f^*(u)]^r\,\frac{du}{u}\right)^{1/r},
\end{equation}
where $f^*$ is the decreasing rearrangement of $|f|$, and
$\|f\|_{L^{p,\infty}}=\sup_{u>0}u^{1/p}f^*(u)$. Thus
$L^{p,p}=L^p$ with equal norms, $L^{p,r_1}\subset L^{p,r_2}$ for
$r_1\le r_2$, and
\begin{equation}\label{eq:indicator}
 \|\ind_E\|_{L^{p,r}}=(p/r)^{1/r}|E|^{1/p}\ (r<\infty),\qquad
 \|\ind_E\|_{L^{p,\infty}}=|E|^{1/p}.
\end{equation}
Interchanging integrals gives, for $r<\infty$,
\begin{equation}\label{eq:layercake}
 \|f\|_{L^{p,r}}^r=p\int_0^\infty\lambda^{r-1}|\{|f|>\lambda\}|^{r/p}\,d\lambda;
\end{equation}
in particular $\|f\|_{L^{p,1}}=p\int_0^\infty|\{|f|>\lambda\}|^{1/p}\,d\lambda$.
Let $f^{**}(u)=\frac1u\int_0^uf^*(v)\,dv$. For $1<p<\infty$ and
$1\le r\le\infty$, it is well known that $\|f\|_{L^{p,r}}$ has the
equivalent Banach lattice norm
\begin{equation}\label{eq:banachnorm}
 \|f\|_{L^{p,r}}^\#=\bigl\|u^{1/p}f^{**}(u)\bigr\|_{L^r(du/u)}.
\end{equation}
Moreover, the Fatou property holds: if $G_k\to G$ almost everywhere,
then $\|G\|_{L^{p,r}}\le\liminf_k\|G_k\|_{L^{p,r}}$. For a Banach space $X$ and an $X$-valued function $G$
we write $\|G\|_{L^{p,r}(X)}=\|\,\|G\|_X\|_{L^{p,r}}$.
We write $\|\cdot\|_\tau$ for the $L^\tau$ norm, $y=(y',y_d)\in\R^{d-1}\times\R$ and similarly $x=(x',x_d)$, and $A\lesssim B$
if $A\le CB$ with $C$ independent of the frequency index and of the
number of summands; $C$ may depend on the dimension $d$, and subscripts
indicate the other parameters on which $C$ may depend. We write $A\sim B$
if $A\lesssim B$ and $B\lesssim A$. Estimates are first proved for smooth compactly
supported (or Schwartz) functions and then extended by continuity.

\subsection{The single average}\label{sec:A1}
By the pointwise bound $M_{\loc}f\le|A_1f|+\Vrho Af$, an estimate for
$\Vrho A$ gives the same estimate for $M_{\loc}$ once $A_1$ satisfies it. We
record when this is the case.
Let $\mathcal T$ be the closed triangle with vertices $(0,0)$, $(1,1)$ and
$(\frac d{d+1},\frac1{d+1})$, on which $A_1$ is of strong type
\cite{Littman,Strichartz}. The point $Q_4$ lies on the edge joining $(0,0)$
and $(\frac d{d+1},\frac1{d+1})$, since $\frac1{q_4}=\frac1d\cdot\frac1{p_4}$,
and the critical segment $[Q_2,Q_3]$ lies in $\mathcal T$; none of these
points is a vertex of $\mathcal T$.

\begin{lemma}\label{lem:A1}
Let $(\frac1p,\frac1q)\in\mathcal T$ be a point other than the vertices of
$\mathcal T$. Then $A_1:L^{p,r}\to L^{q,r}$ for $1\le r\le\infty$.
Consequently, for $1\le r,s\le\infty$,
\begin{equation}\label{eq:A1transfer}
 \|M_{\loc}f\|_{L^{q,\max\{r,s\}}}\lesssim\|f\|_{L^{p,r}}+\|\Vrho Af\|_{L^{q,s}}
\end{equation}
whenever $M_{\loc}f\le|A_1f|+\Vrho Af$, in particular for $f\in C_c^\infty(\R^d)$.
\end{lemma}

\begin{proof}
The point $(\frac1p,\frac1q)$ is an interior point of a segment in
$\mathcal T$ that is neither horizontal nor vertical (an edge of
$\mathcal T$ if the point lies on one). Real interpolation along this
segment \cite[Theorem~5.3.1]{BerghLofstrom} gives the first assertion, and
the second follows from the pointwise bound, since
$L^{q,r}+L^{q,s}\subset L^{q,\max\{r,s\}}$.
\end{proof}

\subsection{A singular example}

The following example from \cite[Proposition~3.5]{HamKahLeeLi} shows that
the input index $1$ is necessary on the critical line $p=p_c$. For
$d\ge2$ let
\[
 f_\star(y)=|y|^{1-d}\bigl(\log(1/|y|)\bigr)^{-1}\ind_{\{|y|<1/4\}}.
\]
Since
$C_c^\infty$ is not dense in $L^{p_c,\infty}$, the blow-up at $f_\star$ alone
does not show that an estimate for $f\in C_c^\infty$ fails. We therefore
include the argument with smooth approximations $f_m$ of $f_\star$.

\begin{lemma}[A singular example]\label{lem:singular}
Let $d\ge2$. Then $f_\star\in L^{p_c,r}(\R^d)$ for every $1<r\le\infty$, and
there are $f_m\in C_c^\infty(\R^d)$ with $0\le f_m\le f_\star$ and
\begin{equation}\label{eq:singularblowup}
 A_{|x|}f_m(x)\uparrow\infty\qquad (m\to\infty),\quad 1<|x|<2.
\end{equation}
Consequently, for $1<r\le\infty$, $1\le q<\infty$ and
$1\le s\le\infty$, the estimate
$\|Mf\|_{L^{q,s}}\lesssim\|f\|_{L^{p_c,r}}$, $f\in C_c^\infty(\R^d)$,
fails for $M=M_{\loc}$ and for $M=M_{\glob}$.
\end{lemma}
\begin{proof}
The function $f_\star$ is radial, and on its support it is decreasing in
$\rho=|y|$. With
$v_d=|B(0,1)|$ we have, for small $u>0$,
\[
 u^{1/p_c}f_\star^*(u)\sim \frac{1}{\log(v_d/u)}.
\]
Thus $u^{1/p_c}f_\star^*(u)$ is bounded, and its $r$-th power is
integrable against $du/u$ near $u=0$ if and only if $r>1$; since $f_\star$
is supported in a bounded set, $f_\star\in L^{p_c,r}$ for $1<r\le\infty$.

We next show that $A_{|x|}f_\star(x)=\infty$ for $1<|x|<2$. Let $t=|x|$
and $\nu=x/t$. If $\angle(\omega,\nu)=\phi$, then
$|x-t\omega|=2t\sin(\phi/2)$, so $\phi/2\le|x-t\omega|\le2\phi$.
Hence, for $0<\phi<c$ with $c$ small,
$f_\star(x-t\omega)\gtrsim\phi^{1-d}(\log(2/\phi))^{-1}$, and in polar
coordinates about $\nu$, in which
$d\sigma(\omega)=c_d(\sin\phi)^{d-2}\,d\phi\,d\sigma_{d-2}$ with
$\phi=\angle(\omega,\nu)$,
\[
 A_tf_\star(x)\gtrsim\int_0^{c}
 \frac{\phi^{1-d}(\sin\phi)^{d-2}}{\log(2/\phi)}\,d\phi
 \gtrsim\int_0^c\frac{d\phi}{\phi\log(2/\phi)}=\infty.
\]
Let $\eta\in C^\infty(\R)$ be nondecreasing, with $\eta=0$ on
$(-\infty,1]$ and $\eta=1$ on $[2,\infty)$, and for $m\ge16$ put
\[
 f_m(y)=f_\star(y)\,\eta(m|y|)\,\eta\bigl(m(\tfrac14-|y|)\bigr).
\]
Then $f_m\in C_c^\infty$, $0\le f_m\le f_\star$, and $f_m\uparrow f_\star$
on $\R^d\setminus\{0\}$. Monotone convergence gives
\eqref{eq:singularblowup}.

Finally, let $G=\{1<|x|<2\}$. Since
$M_{\glob}f_m\ge M_{\loc}f_m\ge A_{|x|}f_m(x)$ on $G$,
\eqref{eq:singularblowup} gives $|\{x\in G:M_{\loc}f_m(x)>K\}|\to|G|$ as $m\to\infty$ for each $K>0$. Hence $\|M_{\glob}f_m\|_{L^{q,s}}\ge\|M_{\loc}f_m\|_{L^{q,s}}\to\infty$,
whereas $\|f_m\|_{L^{p_c,r}}\le\|f_\star\|_{L^{p_c,r}}<\infty$.
\end{proof}

\subsection{Littlewood--Paley pieces}\label{sec:lemma}
Let $\psi_0,\psi\in C_c^\infty(\R^d)$ be real-valued radial functions, with $\psi$ supported away
from the origin, such that
\[
 \psi_0(\xi)+\sum_{j\ge1}\psi(2^{-j}\xi)=1,\qquad \xi\in\R^d,
\]
and put $P_0=\psi_0(D)$ and $P_j=\psi(2^{-j}D)$ for $j\ge1$. Choose real-valued
$\widetilde\psi_0,\widetilde\psi\in C_c^\infty(\R^d)$, with
$\widetilde\psi$ supported away from the origin, such that
$\widetilde\psi_0=1$ on the support of $\psi_0$ and
$\widetilde\psi=1$ on the support of $\psi$, and put
$\widetilde P_0=\widetilde\psi_0(D)$ and
$\widetilde P_j=\widetilde\psi(2^{-j}D)$. Then
$P_j\widetilde P_j=P_j$. The convolution kernels of $\widetilde P_j$ have
uniformly bounded $L^1$ norms, and those of $\nabla\widetilde P_j$ have
$L^1$ norms $O(2^j)$. By Littlewood--Paley theory
\cite[Chapter~IV]{SteinSI}, for $1<\tau<\infty$,
\begin{equation}\label{eq:LPsf}
 \Bigl\|\Bigl(\sum_{j\ge0}|\widetilde P_jf|^2\Bigr)^{1/2}\Bigr\|_\tau
 \lesssim_\tau\|f\|_\tau.
\end{equation}

\begin{lemma}\label{lem:LPsum}
Let $1<\tau<\infty$ and $f\in L^\tau(\R^d)$. Then
\begin{equation}\label{eq:inputsum}
 \Bigl(\sum_{j\ge0}\|\widetilde P_jf\|_\tau^{\max\{2,\tau\}}\Bigr)^{1/\max\{2,\tau\}}
 \lesssim_\tau\|f\|_\tau .
\end{equation}
\end{lemma}
\begin{proof}
If $\tau\le2$, Minkowski's inequality in $\ell^{2/\tau}$ and \eqref{eq:LPsf} give
$(\sum_j\|\widetilde P_jf\|_\tau^2)^{1/2}\le
\|(\sum_j|\widetilde P_jf|^2)^{1/2}\|_\tau\lesssim\|f\|_\tau$. If
$\tau\ge2$, the pointwise inclusion $\ell^2\subset\ell^\tau$ yields $(\sum_j\|\widetilde P_jf\|_\tau^\tau)^{1/\tau}\le
\|(\sum_j|\widetilde P_jf|^2)^{1/2}\|_\tau$, and \eqref{eq:LPsf} applies
again.
\end{proof}
Lemma~\ref{lem:LPsum} is used in the proof of Proposition~\ref{prop:X} and in
Proposition~\ref{prop:single}.

\subsection{A summation lemma with a localized bound}\label{sec:block}
We first recall Bourgain's interpolation argument for sums of dyadic pieces
and then state its strengthening, Lemma~\ref{lem:block}.
Let $X$ be a Banach space, $1<a\le\tilde q<\infty$ and $\delta_0>0$. For $0\le\eta\le1$, define $p_\eta, q_\eta, e(\eta)$ by
\begin{equation}\label{eq:blockexp}
	\frac1{p_\eta}=1-\eta+\frac{\eta}{a},
	\qquad
	\frac1{q_\eta}=\frac{\eta}{\tilde q},
	\qquad
	e(\eta)=(1-\eta) -\delta_0\eta.
\end{equation}
Let $\theta=1/(1+\delta_0)$, so that $e(\theta)=0$, and put $(p,q)=(p_\theta,q_\theta)$. Suppose that linear operators $T_j$, $j\ge0$, satisfy
\begin{equation}\label{eq:blockbourgainpiecesp-1-infty}
    \|T_jf\|_{L^\infty(X)}\le C_0\,2^j\|f\|_1
\end{equation}
and
\begin{equation}\label{eq:blockbourgainpiecesp-aq}
	\|T_jf\|_{L^{\tilde q}(X)}\le C_1\,2^{-\delta_0j}\|f\|_a.
\end{equation}
Interpolation gives
\[
\|T_jf\|_{L^{q_\eta}(X)}
\lesssim C_0^{1-\eta}C_1^\eta
2^{je(\eta)}\|f\|_{p_\eta}.
\]
At $\eta=\theta$ the power of $2^j$ vanishes, and Bourgain's interpolation argument
\cite{Bourgain} gives a restricted weak-type estimate for the sum of operators,
\begin{equation}\label{eq:blockbourgain}
	\Big\|\sum_{j\ge0}T_jf\Big\|_{L^{q,\infty}(X)}
	\lesssim
	C_0^{1-\theta}C_1^\theta\|f\|_{L^{p,1}}.
\end{equation}

The following lemma gives the smaller target space $L^{q,p}(X)$ by replacing \eqref{eq:blockbourgainpiecesp-1-infty} with an estimate for bounded functions supported on unions of cubes.

\begin{lemma}\label{lem:block}
	With the notation above, let $0\le t<\theta$ and $\varepsilon_0>0$, and put
	$\gamma=e(t)>0$.
	For $j\ge0$, assume that $T_j$ are linear maps from $L^a(\R^d)$ to strongly measurable $X$-valued functions on $\R^d$, and satisfy
	\begin{enumerate}[leftmargin=2.5em,itemsep=2pt]
		\item[\textup{(I)}]\phantomsection\label{hyp:I}
		for $f\in L^a$,
		\[
		\|T_jf\|_{L^{\tilde q}(X)}\le C_I\,2^{-\delta_0j}\|\widetilde P_jf\|_a ;
		\]
		\item[\textup{(L)}]\phantomsection\label{hyp:L}
		for every finite family of disjoint dyadic cubes of side length $\Delta$, with
		union $U$, and every measurable $b$ with $|b|\le\ind_U$,
		\[
		\|T_jb\|_{L^{q_t,\infty}(X)}\le C_L\,2^{\gamma j}\,|U|^{1/p_t}
		\min\{1,(2^j\Delta)^{-\varepsilon_0}\}.
		\]
	\end{enumerate}
	Then $1<p<a\le\tilde q<q$, the series $Tf=\sum_jT_jf$ converges
	absolutely in $L^{\tilde q}(X)$ for $f\in L^a$, and
	\begin{equation}\label{eq:blockconcl}
		\|Tf\|_{L^{q,p}(X)}\le C\,\|f\|_{L^{p,1}},\qquad f\in L^a\cap L^{p,1},
	\end{equation}
	with $C$ depending on $d,a,\tilde q,\delta_0,t,\varepsilon_0,C_I,C_L$ and the
	cutoff functions. Consequently $T$ extends uniquely to a bounded map from $L^{p,1}$
	to $L^{q,p}(X)$.
\end{lemma}

Here $L^{\infty,\infty}=L^\infty$. The points
$\mathcal P_\eta=(1/p_\eta,1/q_\eta)$ form the segment from $\mathcal P_0=(1,0)$ to
$\mathcal P_1=(1/a,1/\tilde q)$. Thus \hyp{I} is a bound at $\mathcal P_1$, the conclusion
holds at $\mathcal P_\theta$, where the growth and the decay balance since $e(\theta)=0$, and
\hyp{L} is a bound at $\mathcal P_t$, $t<\theta$; see Figure~\ref{fig:segment} below.

Hypothesis \hyp{I} is \eqref{eq:blockbourgainpiecesp-aq} with $f$ replaced
by $\widetilde P_jf$ on the right-hand side. It implies
\eqref{eq:blockbourgainpiecesp-aq}, and the converse holds when
$T_j=T_j\widetilde P_j$, as for the pieces in this paper. The projection is
needed only for the cancellation estimate \eqref{eq:Pjcancel}; see
Remark~\ref{rem:blockLs}\textup{(i)}.
Hypothesis \hyp{L} is of a different nature. For $2^j\Delta\le1$ it follows
from interpolation between \eqref{eq:blockbourgainpiecesp-1-infty} and
\eqref{eq:blockbourgainpiecesp-aq}, which gives
$\|T_jb\|_{L^{q_t}(X)}\lesssim2^{\gamma j}|U|^{1/p_t}$ for $|b|\le\ind_U$.
For $2^j\Delta>1$ it requires the additional gain
$(2^j\Delta)^{-\varepsilon_0}$, which does not follow from
\eqref{eq:blockbourgainpiecesp-1-infty} and
\eqref{eq:blockbourgainpiecesp-aq}. This gain improves the target space
$L^{q,\infty}(X)$ in \eqref{eq:blockbourgain} to $L^{q,p}(X)$, and it cannot
be dropped (Remark~\ref{rem:blockLs}\textup{(iii)}).

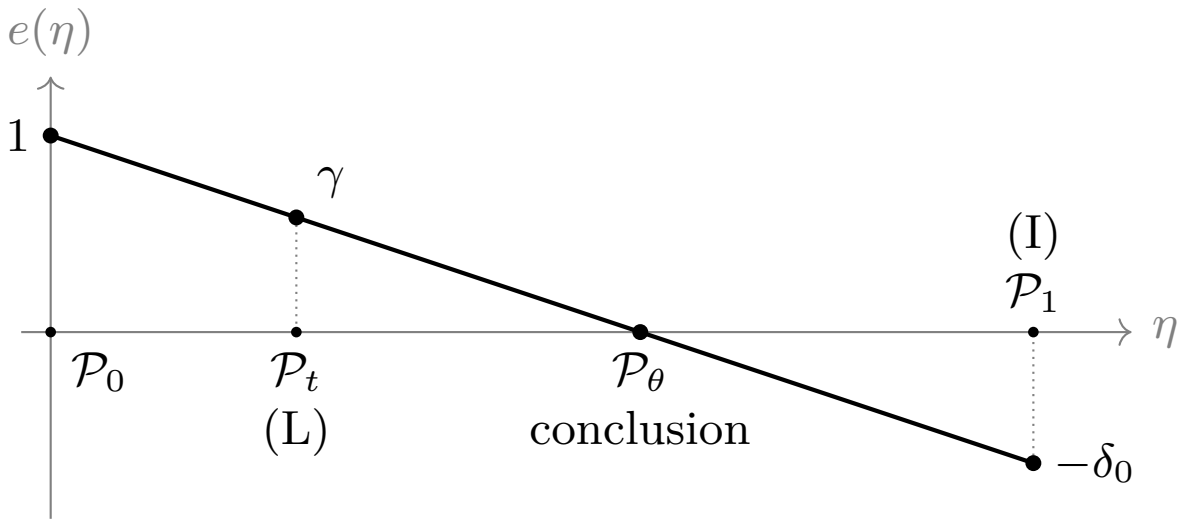
\begin{figure}[!htbp]
\centering
\begin{tikzpicture}[x=6.5cm,y=1.3cm,font=\footnotesize]
 \draw[->,gray] (-0.03,0)--(1.1,0) node[right]{$\eta$};
 \draw[->,gray] (0,-0.95)--(0,1.3) node[above]{$e(\eta)$};
 \draw[thick] (0,1)--(1,-0.6667);
 \draw[gray,densely dotted] (0.25,0.5833)--(0.25,0);
 \draw[gray,densely dotted] (1,-0.6667)--(1,0);
 \foreach \x/\y in {0/1,0.25/0.5833,0.6/0,1/-0.6667}{\fill (\x,\y) circle(1.5pt);}
 \fill (0,0) circle(1pt); \fill (0.25,0) circle(1pt); \fill (1,0) circle(1pt);
 \node[left] at (0,1){$1$};
 \node[above right] at (0.25,0.5833){$\gamma$};
 \node[right] at (1,-0.6667){$-\delta_0$};
 \node[below right,align=left] at (0,0){$\mathcal P_0$};
 \node[below,align=center] at (0.25,0){$\mathcal P_t$\\\hyp{L}};
 \node[below,align=center] at (0.6,0){$\mathcal P_\theta$\\conclusion};
 \node[above,align=center] at (1,0){\hyp{I}\\$\mathcal P_1$};
\end{tikzpicture}
\caption{The exponents in Lemma~\ref{lem:block}. The exponent $e(\eta)$ of
$2^j$ is affine in $\eta$, and $\mathcal P_\eta$ is marked at $\eta$.}
\label{fig:segment}
\end{figure}

The case $t=0$, that is $q_t=\infty$, is the one used in this paper. Then
$p_t=1$ and $\gamma=1$, and \hyp{L} reads
\begin{equation}\label{eq:Linfty}
 \|T_jb\|_{L^\infty(X)}\le C_L2^j|U|\min\{1,(2^j\Delta)^{-\varepsilon_0}\}.
\end{equation}
We call \eqref{eq:Linfty} the $L^\infty$ form of \hyp{L}. Suppose $U$ is a finite union of disjoint dyadic cubes $R$ of side length $\Delta$. By summing over these cubes $R$, \eqref{eq:Linfty} follows from the bound
\begin{equation}\label{eq:Lcube}
 \|T_jb(x)\|_X\le C_L\,2^j|R|\min\{1,(2^j\Delta)^{-\varepsilon_0}\}
 \quad\text{a.e. }x,
\end{equation}
for every such cube $R$ and every measurable $b$ with
$|b|\le\ind_R$. For $t>0$, a bound for single cubes does not suffice: summing the
bounds for the $N$ cubes of $U$ gives a bound proportional to
$N\Delta^{d/p_t}$, whereas \hyp{L} requires
$|U|^{1/p_t}=N^{1/p_t}\Delta^{d/p_t}$, which is smaller by the factor
$N^{1-1/p_t}$ since $p_t>1$.

The proof uses the following summation over spatial scales.

\begin{lemma}\label{lem:sumscale}
Let $1\le p_0<p_1<\infty$, $1<q_1<q_0\le\infty$ and $\gamma_0,\gamma_1>0$, and
define $\mu,p,q$ by
\begin{equation}\label{eq:musid}
 \mu=\frac{\gamma_0}{\gamma_0+\gamma_1},\qquad
 \frac1p=\frac{1-\mu}{p_0}+\frac\mu{p_1},\qquad
 \frac1q=\frac{1-\mu}{q_0}+\frac\mu{q_1}.
\end{equation}
Let $M_0,M_1>0$, and let measurable $G_n\ge0$ and $w_n\ge0$, $n\in\Z$,
satisfy $\sum_nw_n<\infty$ and
\begin{equation}\label{eq:sumscalehyp}
 \|G_n\|_{L^{q_0,\infty}}\le M_0\,2^{\gamma_0n}w_n^{1/p_0},\qquad
 \|G_n\|_{L^{q_1,\infty}}\le M_1\,2^{-\gamma_1n}w_n^{1/p_1}.
\end{equation}
Then
\[
 \Bigl\|\sum_nG_n\Bigr\|_{L^{q,p}}\lesssim M_0^{1-\mu}M_1^{\mu}
 \Bigl(\sum_nw_n\Bigr)^{1/p}.
\]
\end{lemma}

\begin{proof}[Proof of Lemma~\ref{lem:sumscale}]
By \eqref{eq:sumscalehyp}, $G_n=0$ almost everywhere if $w_n=0$. By the Fatou property in Section~\ref{sec:prelim}, it suffices to treat finitely many $n$, all with $w_n>0$. Put
\[ \alpha_n=M_0\,2^{\gamma_0n}w_n^{1/p_0}, \quad \beta_n=M_1\,2^{-\gamma_1n}w_n^{1/p_1}.\] By the definition of the
$L^{r,\infty}$ norm in Section~\ref{sec:prelim},
\[G_n^*(u)\le\min\{\alpha_nu^{-1/q_0},\beta_nu^{-1/q_1}\},\] and averaging gives
the same bound for $G_n^{**}$ up to the factor $\max\{q_0',q_1'\}$, with
$q_0'=1$ if $q_0=\infty$. Hence
\[
u^{1/q}G_n^{**}(u)\lesssim\min \{\alpha_nu^{1/q-1/q_0},\beta_n u^{1/q-1/q_1}\}.
\]
Set
\[
u_n=(\beta_n/\alpha_n)^{c},\quad c=\Bigl(\frac1{q_1}-\frac1{q_0}\Bigr)^{-1},
\]
so that $\alpha_nu_n^{1/q-1/q_0}=\beta_n u_n^{1/q-1/q_1}$. Let
\[
 \Theta(v)=\begin{cases}v^{1/q-1/q_0},&0<v\le1,\\ v^{1/q-1/q_1},&\quad v\ge1.\end{cases}
\]
Then
\[
 u^{1/q}G_n^{**}(u)\lesssim\alpha_nu_n^{1/q-1/q_0}\,\Theta(u/u_n),
\]
and, by \eqref{eq:musid},
\[
 \alpha_nu_n^{1/q-1/q_0}=\alpha_n^{1-\mu}\beta_n^{\mu}
 =M_0^{1-\mu}M_1^\mu\,w_n^{1/p}.
\]
Since $1/q-1/q_0>0$ and $1/q-1/q_1<0$, it follows that
$\int_0^\infty\Theta(v)\,dv/v<\infty$,
$\sup_{u>0}\sum_{k\in\Z}\Theta(u/2^k)<\infty$, and
$\Theta(v')\lesssim\Theta(v)$ for $v/2\le v'\le v$.

For $k\in \mathbb{Z}$, define $I_k=\{n:2^k\le u_n<2^{k+1}\}$ and put $W_k=\sum_{n\in I_k}w_n$. Put $\kappa=(\frac1{p_0}-\frac1{p_1})^{-1}>0$. Solving the definition of $u_n$ for $w_n$ gives
\[
 w_n=\Bigl(\frac{M_1}{M_0}\Bigr)^{\kappa}
 2^{-(\gamma_0+\gamma_1)\kappa n}\,u_n^{-\kappa/c}.
\]
Hence, with $n_0=\min I_k$, we have
$w_n\lesssim w_{n_0}2^{-(\gamma_0+\gamma_1)\kappa(n-n_0)}$
for $n\in I_k$, and therefore
$\sum_{n\in I_k}w_n^{1/p}\lesssim w_{n_0}^{1/p}\le W_k^{1/p}$. For
$G=\sum_nG_n$, subadditivity of $g\mapsto g^{**}$ gives
\[
 u^{1/q}G^*(u)\le u^{1/q}\sum_nG_n^{**}(u)\lesssim M_0^{1-\mu}M_1^\mu
 \sum_kW_k^{1/p}\Theta(u/2^k).
\]
By H\"older's inequality in $k$ with the weights $\Theta(u/2^k)$, whose sum is
bounded uniformly in $u$,
\[
 \Bigl(\sum_kW_k^{1/p}\Theta(u/2^k)\Bigr)^p\lesssim\sum_kW_k\Theta(u/2^k).
\]
Integrating against $du/u$ and using $\int_0^\infty\Theta(v)\,dv/v<\infty$, we obtain
$\|G\|_{L^{q,p}}^p\lesssim(M_0^{1-\mu}M_1^\mu)^p\sum_kW_k$.
\end{proof}

\begin{proof}[Proof of Lemma~\ref{lem:block}]
	By \eqref{eq:blockexp}, $1<p<a\le\tilde q<q$. By \hyp{I} and
	$\|\widetilde P_jf\|_a\lesssim\|f\|_a$, we have
	$\sum_j\|T_jf\|_{L^{\tilde q}(X)}\lesssim\|f\|_a$; thus the series
	$Tf=\sum_jT_jf$ converges absolutely in $L^{\tilde q}(X)$, and
	$T:L^a\to L^{\tilde q}(X)$ is bounded. The main step is the estimate
	\begin{equation}\label{eq:blockbdd}
		\|Tf\|_{L^{q,p}(X)}\lesssim\|f\|_1^{1/p}\|f\|_\infty^{1-1/p},
		\qquad f\in L^1\cap L^\infty .
	\end{equation}
	We first deduce the lemma from \eqref{eq:blockbdd}, and then prove
	\eqref{eq:blockbdd}.

	\emph{Step 1: proof of the lemma, assuming \eqref{eq:blockbdd}.} Let $f$ be a simple function with support of
	finite measure, and let $E_k=\{2^k<|f|\le2^{k+1}\}$. Applying \eqref{eq:blockbdd} to $f\ind_{E_k}$ and using the triangle inequality and \eqref{eq:layercake}, we obtain
	\[
	\|Tf\|_{L^{q,p}(X)}\lesssim\sum_k2^{k+1}|E_k|^{1/p}
	\le4\sum_k\int_{2^{k-1}}^{2^k}|\{|f|>\lambda\}|^{1/p}\,d\lambda
	\le\frac4p\|f\|_{L^{p,1}}.
	\]
	Simple functions with support of finite measure
	are dense in $L^{p,1}$ and in $L^a\cap L^{p,1}$ with the sum of the two
	norms. Hence $T$ extends uniquely to $L^{p,1}$, and the extension agrees on
	$L^a\cap L^{p,1}$, by uniqueness of limits in measure.

	\emph{Step 2: reduction of \eqref{eq:blockbdd} to cubes.} Let $\mathcal R$
	be a finite family of disjoint dyadic cubes, and let
	$b=\sum_{R\in\mathcal R}b_R$, where $b_R\in L^\infty$, $\supp b_R\subset R$
	and $\int_Rb_R=0$. We show in Step~3 that
	\begin{equation}\label{eq:blockall}
		\|Tb\|_{L^{q,p}(X)}
		\lesssim\|b\|_\infty
		\Bigl(\sum_{R\in\mathcal R}|R|\Bigr)^{1/p}.
	\end{equation}

	Assuming this, let $f\in L^1\cap L^\infty$. By homogeneity, it suffices to prove \eqref{eq:blockbdd} for $\|f\|_\infty=1$. For $0<\lambda\le1$, let $g_\lambda$ be the good part of the Calder\'on--Zygmund decomposition of $f$ at height $\lambda$. Denote the family of bad cubes by
	$\mathcal R_\lambda$, and put
	$\Omega_\lambda=\bigcup_{R\in\mathcal R_\lambda}R$.
	The standard properties of the decomposition give
	\[ g_1=f, \quad \|g_\lambda\|_\infty\lesssim\lambda, \quad \|g_\lambda\|_1\le\|f\|_1, \text{ and }|\Omega_\lambda|\le\lambda^{-1}\|f\|_1.\] For $0<\lambda\le1/2$, the function $g_{2\lambda}-g_\lambda$ vanishes off $\Omega_\lambda$, is bounded by $3\cdot 2^d\lambda$, and has integral zero on each
	$R\in\mathcal R_\lambda$, since replacing $f$ by its averages on the cubes
	of $\mathcal R_{2\lambda}$ contained in $R$ preserves $\int_Rf$. Applying \eqref{eq:blockall} to finite subfamilies of $\mathcal R_\lambda$ and using the Fatou property, we obtain
	\[
	\|T(g_{2\lambda}-g_\lambda)\|_{L^{q,p}(X)}
	\lesssim\lambda|\Omega_\lambda|^{1/p}
	\le\|f\|_1^{1/p}\lambda^{1-1/p}.
	\]
	Since $g_1=f$, we have $f-g_{2^{-K}}=\sum_{k=1}^K(g_{2^{1-k}}-g_{2^{-k}})$.
	The triangle inequality and $p>1$ give
	\[
	\|T(f-g_{2^{-K}})\|_{L^{q,p}(X)}
	\lesssim
	\|f\|_1^{1/p}\sum_{k=1}^K2^{-k(1-1/p)}
	\lesssim\|f\|_1^{1/p}.
	\]
	As $K\to\infty$, $g_{2^{-K}}\to0$ in $L^a$. The boundedness of $T:L^a\to L^{\tilde q}(X)$ and the Fatou property give
	$\|Tf\|_{L^{q,p}(X)}\lesssim\|f\|_1^{1/p}$.

	\emph{Step 3: proof of \eqref{eq:blockall}.} For $n\in\Z$, let
	$\mathcal R_n$ be the family of cubes in $\mathcal R$ of side length
	$2^{-n}$, and put
	\[ b_n=\sum_{R\in\mathcal R_n}b_R, \quad
	V_n=\sum_{R\in\mathcal R_n}|R|,\] so that $b=\sum_nb_n$ and
	$\sum_nV_n=\sum_{R\in\mathcal R}|R|$. We first establish two estimates for $T_jb_n$:
	\begin{equation}\label{eq:blocksize}
		\|T_jb_n\|_{L^{q_t,\infty}(X)}
		\le C_L\,\|b_n\|_\infty\,2^{\gamma j}
		V_n^{1/p_t}\min\{1,2^{-\varepsilon_0(j-n)}\},
	\end{equation}
	and
	\begin{equation}\label{eq:blockimp}
		\|T_jb_n\|_{L^{\tilde q}(X)}
		\lesssim C_I\,\|b_n\|_\infty\,2^{-\delta_0j}
		V_n^{1/a}\min\{1,2^{j-n}\}.
	\end{equation}
	Estimate \eqref{eq:blocksize} follows immediately by applying
	\hyp{L} to $b_n/\|b_n\|_\infty$. To prove \eqref{eq:blockimp},
	we first use cancellation to show that
	\begin{equation}\label{eq:Pjcancel}
		\|\widetilde P_jb_n\|_a
		\lesssim\min\{1,2^{j-n}\}\|b_n\|_a.
	\end{equation}
	The estimate with factor $1$ follows from the uniform $L^1$
	bounds on the kernels. For the other, let
	$\varphi\in L^{a'}$, put $H=\widetilde P_j^*\varphi$,
	and let $H_R$ be the average of $H$ on $R$.
	By cancellation of $b_R$, H\"older's inequality over the disjoint cubes, Poincar\'e's inequality on each cube, and the $L^1$ bound for the kernel of $\nabla\widetilde P_j$,
	\begin{align*}
		|\langle\widetilde P_jb_n,\varphi\rangle|
		&=\Bigl|\sum_{R\in\mathcal R_n}
		\int_Rb_R\,\overline{(H-H_R)}\Bigr|\le\|b_n\|_a
		\Bigl(\sum_{R\in\mathcal R_n}
		\|H-H_R\|_{L^{a'}(R)}^{a'}\Bigr)^{1/a'}\\
		&\lesssim2^{-n}\|b_n\|_a\|\nabla H\|_{a'}\lesssim2^{j-n}\|b_n\|_a\|\varphi\|_{a'}.
	\end{align*}
	Duality gives \eqref{eq:Pjcancel}. Combining \hyp{I},
	\eqref{eq:Pjcancel}, and $\|b_n\|_a\le\|b_n\|_\infty V_n^{1/a}$,
	we obtain \eqref{eq:blockimp}.

	Fix $h\in\Z$, and set $G_n(x)=\|(T_{n+h}b_n)(x)\|_X$
	for $n+h\ge0$, and $G_n=0$ otherwise.
	Taking $j=n+h$ in \eqref{eq:blocksize} and \eqref{eq:blockimp} and using
	$\|b_n\|_\infty\le\|b\|_\infty$ and $L^{\tilde q}\subset L^{\tilde q,\infty}$, we obtain
	\begin{align*}
		\|G_n\|_{L^{q_t,\infty}}
		&\le C_L\,\|b\|_\infty\,c_h^{(L)}
		2^{\gamma n}V_n^{1/p_t},\\
		\|G_n\|_{L^{\tilde q,\infty}}
		&\lesssim C_I\,\|b\|_\infty\,c_h^{(\rm imp)}
		2^{-\delta_0n}V_n^{1/a},
	\end{align*}
	where $c_h^{(L)}=2^{\gamma h}\min\{1,2^{-\varepsilon_0h}\}$ and
	$c_h^{(\rm imp)}=2^{-\delta_0h}\min\{1,2^h\}$.
	We apply Lemma~\ref{lem:sumscale} with $(p_0,q_0)=(p_t,q_t)$,
	$(p_1,q_1)=(a,\tilde q)$, $\gamma_0=\gamma$, $\gamma_1=\delta_0$ and
	$w_n=V_n$. Since $\eta\mapsto(1/p_\eta,1/q_\eta,e(\eta))$ is affine and
	$e(\theta)=0$, the number $\mu$ in \eqref{eq:musid} equals
	$(\theta-t)/(1-t)$; thus $\mathcal P_\theta=(1-\mu)\mathcal P_t+\mu\mathcal P_1$,
	and $p,q$ in \eqref{eq:musid} are the exponents of Lemma~\ref{lem:block}.
	We obtain
	\[
	\Bigl\|
	\sum_{n:\,n+h\ge0}\|T_{n+h}b_n\|_X
	\Bigr\|_{L^{q,p}}
	\lesssim
	\mathfrak c_h\|b\|_\infty
	\Bigl(\sum_{R\in\mathcal R}|R|\Bigr)^{1/p},
	\]
	where $\mathfrak c_h
	=(c_h^{(L)})^{1-\mu}(c_h^{(\rm imp)})^\mu$. Since $(1-\mu)\gamma=\mu\delta_0$,
	\begin{equation}\label{eq:blockch}
		\mathfrak c_h=\begin{cases}2^{h[\gamma(1-\mu)+(1-\delta_0)\mu]}=2^{\mu h},&h<0,\\
			2^{h[(\gamma-\varepsilon_0)(1-\mu)-\delta_0\mu]}=2^{-\varepsilon_0(1-\mu)h},&h\ge0.\end{cases}
	\end{equation}
	Since $0<\mu<1$ and $\varepsilon_0>0$,
	$\sum_h\mathfrak c_h<\infty$, and therefore
	\[
	\sum_h \Bigl\|
	\sum_{n:\,n+h\ge0}\|T_{n+h}b_n\|_X
	\Bigr\|_{L^{q,p}}
	\lesssim\|b\|_\infty
	\Bigl(\sum_{R\in\mathcal R}|R|\Bigr)^{1/p}.
	\]

	Finally, the series $\sum_j\|T_jb\|_{L^{\tilde q}(X)}$
	converges, so the partial sums of $\sum_jT_jb$ converge to $Tb$ almost
	everywhere, and
	\[
	\|Tb\|_X\le\sum_{j\ge0}\sum_n\|T_jb_n\|_X=\sum_{h\in\Z}\ \sum_{n:\,n+h\ge0}\|T_{n+h}b_n\|_X.
	\]
		Thus the triangle inequality for \eqref{eq:banachnorm} gives \eqref{eq:blockall}.
\end{proof}

\begin{remark}\label{rem:blockLs}
\textup{(i)} \emph{The roles of the hypotheses.}
In the proof, the relative frequencies $h=j-n<0$ and $h\ge0$ are controlled
by different hypotheses. For $h<0$, the decay $2^{\mu h}$ in
\eqref{eq:blockch} comes from \hyp{I} and the cancellation estimate
\eqref{eq:Pjcancel}; without cancellation, one only has $\mathfrak c_h=1$ for $h<0$.
For $h\ge0$, it comes from the gain $(2^j\Delta)^{-\varepsilon_0}$ in
\hyp{L}. For related arguments with Calder\'on--Zygmund decompositions and
relative frequencies, see \cite{STW} and, with cubes on the output side,
\cite{PRS}.

\textup{(ii)} \emph{Other forms of \hyp{L}.} Suppose that \hyp{I} holds and
that \hyp{L} holds at $\mathcal P_t$ with gain $\varepsilon_0$. Let
$t<t^\flat<\theta$ and $t^\flat=(1-\nu)t+\nu$. For $U$ and $b$ as in
\hyp{L}, \hyp{I} gives
$\|T_jb\|_{L^{\tilde q}(X)}\lesssim2^{-\delta_0j}|U|^{1/a}$, and
\[
 \|T_jb\|_{L^{q_{t^\flat},\infty}(X)}\le\|T_jb\|_{L^{q_t,\infty}(X)}^{1-\nu}\|T_jb\|_{L^{\tilde q,\infty}(X)}^{\nu}.
\]
Since $e$ and $1/p_\eta$ are affine, \hyp{L} holds at $\mathcal P_{t^\flat}$
with gain $(1-\nu)\varepsilon_0$. Thus \hyp{L} becomes weaker as $t$
increases. The strongest case $t=0$ is also the easiest to verify, since it
follows from the bound \eqref{eq:Lcube} for single cubes, which involves only
the size of the kernel of $T_j$.

More generally, the point $\mathcal P_0=(1,0)$ plays no special role. Let
$1\le r<a$, $\tilde q<s\le\infty$ and $\alpha>0$, and replace
\eqref{eq:blockexp} by
\[
 \frac1{p_\eta}=\frac{1-\eta}r+\frac\eta a,\qquad
 \frac1{q_\eta}=\frac{1-\eta}s+\frac\eta{\tilde q},\qquad
 e(\eta)=(1-\eta)\alpha-\delta_0\eta,
\]
so that $\theta=\alpha/(\alpha+\delta_0)$. Then Lemma~\ref{lem:block} and its
proof remain valid, since Lemma~\ref{lem:sumscale} is stated for general
exponents. The reduction to single cubes requires $p_t=1$, that is, $r=1$ and
$t=0$, and \eqref{eq:Lcube} requires in addition $s=\infty$. Otherwise
\hyp{L} must be verified on unions of cubes, which requires some almost
orthogonality between the contributions of different cubes; such forms may
be useful for operators with oscillating kernels. We use only
$(r,s)=(1,\infty)$.

\textup{(iii)} \emph{Sharpness.} For $t=0$, the condition $\varepsilon_0>0$
cannot be dropped. If $\varepsilon_0=0$, then $\mathfrak c_h=1$ for all
$h\ge0$, so the sum over $h$ diverges, and the conclusion itself may fail: the example of
Appendix~\ref{app:sharp} satisfies \hyp{I} and \eqref{eq:Lcube} with
$\varepsilon_0=0$ but is not bounded from $L^{p_c,1}$ to $L^{d,s}$ for any
$s<2$, whereas the lemma would give $L^{p_c,1}\to L^{d,p_c}$ with $p_c<2$.

\textup{(iv)} \emph{The Lorentz indices.} The conclusion \eqref{eq:blockconcl}
cannot be improved under the hypotheses of Lemma~\ref{lem:block}: at $Q_3$
the operators $T_jf=\mathcal A_jf$ with $X=\mathbf B_\varrho$ satisfy \hyp{I}
and \eqref{eq:Linfty} (Section~\ref{sec:variation}) and dominate $M_{\loc}$
by \eqref{eq:var:embed}, so Proposition~\ref{cor:variation} excludes both
$L^{p,r}$, $r>1$, in place of $L^{p,1}$ and $L^{q,s}$, $s<p$, in place of
$L^{q,p}$. The input index $1$ comes from the triangle inequality over the
level sets $E_k$ in Step~1 of the proof.
\end{remark}

\subsection{A summation result based on square summability}\label{sec:single}
The following summation result is not used in the proofs of our main
results, but it complements Lemma~\ref{lem:block}. It is the form of
Bourgain's argument used for restricted endpoint estimates. In place of hypothesis \hyp{L}, it uses
the square summability of the Littlewood--Paley pieces of the input
(Lemma~\ref{lem:LPsum}). Related arguments appear in
\cite[Section~2]{ChamorroLemarie}, \cite[Lemma~4.2]{LeeZhao} and
\cite[Lemma~2.7]{BORSS}.

\begin{proposition}\label{prop:single}
Let $1<p_0,p_1\le2$, $1<q_0,q_1<\infty$ with $q_0\ne q_1$, and
$\alpha,\beta>0$. Define $p,q$ by
\begin{equation}\label{eq:exponents}
 \frac1p=\frac{1-\theta}{p_0}+\frac\theta{p_1},\qquad
 \frac1q=\frac{1-\theta}{q_0}+\frac\theta{q_1},\qquad
 \theta=\frac{\alpha}{\alpha+\beta}.
\end{equation}
Let $(Y,\nu)$ be a $\sigma$-finite measure space, and let $T$ map
$\mathcal S(\R^d)$ to measurable functions on $Y$. Assume that $T$ is
linear, or nonnegative and sublinear, that is, $0\le T(f+h)\le Tf+Th$
and $T(zf)=|z|Tf$, and that $Tf_k\to Tf$ in measure on each subset of $Y$ of finite
measure whenever $f_k\to f$ in $\mathcal S(\R^d)$. Suppose
that for all $j\ge0$ and $f\in\mathcal S$,
\begin{equation}\label{eq:TPbounds}
 \|TP_jf\|_{q_0}\le M_0 2^{\alpha j}\|f\|_{p_0},\qquad
 \|TP_jf\|_{q_1}\le M_1 2^{-\beta j}\|f\|_{p_1}.
\end{equation}
Then, for $f\in\mathcal S$,
\begin{equation}\label{eq:singleproduct}
 \|Tf\|_{L^{q,2}}
 \le\Bigl\|\sum_{j\ge0}|TP_jf|\Bigr\|_{L^{q,2}}
 \lesssim M_0^{1-\theta}M_1^\theta
       \|f\|_{p_0}^{1-\theta}\|f\|_{p_1}^\theta,
\end{equation}
and $T$ has a unique continuous extension to $L^{p,1}(\R^d)$ with
\begin{equation}\label{eq:Tendpoint}
 \|Tf\|_{L^{q,2}(Y)}
 \lesssim M_0^{1-\theta}M_1^\theta\|f\|_{L^{p,1}(\R^d)}.
\end{equation}
\end{proposition}

If only $1<p_0,p_1<\infty$ is assumed, the same holds with $L^{q,2}$
replaced by $L^{q,s}$, where $s=\max\{2,p_0,p_1\}$
(Remark~\ref{rem:single2}). The proof is given in
Appendix~\ref{app:single}.

The two summation results are not comparable. When both apply,
Lemma~\ref{lem:block} gives a smaller output index, $p$ in place of $2$; for
instance, Proposition~\ref{prop:single}, applied with the estimates of
Section~\ref{sec:variation}, gives only the targets $L^{d,2}$ and
$L^{q_4,2}$ at $Q_3$ and $Q_4$. On the other hand,
Proposition~\ref{prop:single} allows general growing estimates
$L^{p_0}\to L^{q_0}$, and it applies when the localized bound
\eqref{eq:Lcube} holds only with $\varepsilon_0=0$, where the conclusion of
Lemma~\ref{lem:block} fails in general (Appendix~\ref{app:sharp}). An example is the vertex
$(\frac{d-2}{d-1},\frac1{d-1})$ for $V_1A$ discussed in
Section~\ref{sec:open}. The output index $2$ in \eqref{eq:Tendpoint} cannot
be lowered under these hypotheses, even for the exponents of $M_{\loc}$ at
$Q_3$ (Appendix~\ref{app:sharp}).

\section{Restricted Lorentz estimates at \texorpdfstring{$Q_3$}{Q3} and \texorpdfstring{$Q_4$}{Q4}}\label{sec:variation}
In this section we prove Theorems~\ref{thm:variation} and~\ref{thm:Q4}\itm{a}
by applying Lemma~\ref{lem:block} to a Besov norm in $t$ that dominates the
variation. Throughout, $d\ge3$, except in Lemmas~\ref{lem:kernel}--\ref{lem:cubeB},
which hold for $d\ge2$.

Let $\chi_0\in C_c^\infty(\R)$
satisfy $\chi_0=1$ on a neighborhood of $I$ and $\supp\chi_0\subset[1/2,4]$, and
put $\mathcal Af(x,t)=\chi_0(t)A_tf(x)$ and $\mathcal A_jf=\mathcal A(P_jf)$. For
$1\le\varrho<\infty$ let $\mathbf B_\varrho=B^{1/\varrho}_{\varrho,1}(\R)$, with
norm
\[\|g\|_{\mathbf B_\varrho}=\sum_{l\ge0}2^{l/\varrho}\|\Lambda_lg\|_{L^\varrho},\]
where $(\Lambda_l)_{l\ge0}$ is the Littlewood--Paley decomposition in $t$
defined as in Section~\ref{sec:lemma} with $d=1$. The estimates
below do not depend on the choice of these cutoff functions. By the embedding of
$\mathbf B_\varrho$ into the space of functions of bounded $\varrho$-variation
(see, for example, \cite[p.~6729]{JSW})
and Bernstein's inequality,
\begin{equation}\label{eq:var:embed}
 \Vrho(g|_I)+\sup_{t\in I}|g(t)|\lesssim\|g\|_{\mathbf B_\varrho}.
\end{equation}

\subsection{The $L^p$-improving estimates}
We recall the $L^p$-improving estimates for single pieces; they give
hypothesis \hyp{I} of Lemma~\ref{lem:block}.

\begin{lemma}\label{lem:var:pieces}
Let $1<\varrho\le2$ and $\bar q=\frac{d+1}{d-1}\varrho'$. Uniformly in $j\ge0$,
\begin{align*}
 \|\mathcal A_jf\|_{L^\infty(\mathbf B_\varrho)}&\lesssim2^j\|f\|_{L^1},\\
 \|\mathcal A_jf\|_{L^{\varrho'}(\mathbf B_\varrho)}&\lesssim
   2^{-j(\frac{d-1}{\varrho'}-\frac1\varrho)}\|f\|_{L^\varrho},\\
 \|\mathcal A_jf\|_{L^{\bar q}(\mathbf B_\varrho)}&\lesssim
   2^{-j(\frac d{\bar q}-\frac1\varrho)}\|f\|_{L^\varrho}.
\end{align*}
\end{lemma}
These are the estimates in the proofs of \cite[Lemmas~4.10 and~4.11]{BORSS};
see also \cite{Lee} for the maximal function. They are obtained from the bounds
\begin{equation}\label{eq:mixedBORSS}
\begin{aligned}
 \|\mathcal A_jf\|_{L^\infty(L^\varrho)}&\lesssim2^{j(1-\frac1\varrho)}\|f\|_{L^1},\\
 \|\mathcal A_jf\|_{L^{\varrho'}(L^\varrho)}&\lesssim2^{-j\frac{d-1}{\varrho'}}\|f\|_{L^\varrho},\\
 \|\mathcal A_jf\|_{L^{\bar q}(L^\varrho)}&\lesssim2^{-j\frac d{\bar q}}\|f\|_{L^\varrho}.
\end{aligned}
\end{equation}
The first follows from Lemma~\ref{lem:kernel} below by Minkowski's inequality and H\"older's inequality
in $t$, and the second and third are \cite[Proposition~4.3(A),(E)]{BORSS}
with $(p,q)=(\varrho,\varrho')$ and $(\varrho,\bar q)$, whose hypotheses hold
since $\varrho\le2$. The lemma follows by \cite[Corollary~2.6]{BORSS}, which replaces $L^\varrho_t$ by $\mathbf B_\varrho$ at the cost of a factor $2^{j/\varrho}$.

We record the exponents. The second and third estimates of
Lemma~\ref{lem:var:pieces} give hypothesis \hyp{I} of Lemma~\ref{lem:block}
with $a=\varrho$, $X=\mathbf B_\varrho$ and
\begin{equation}\label{eq:qeps}
	(\tilde q,\delta_0)=\Bigl(\varrho',\ \frac{d-1}{\varrho'}-\frac1\varrho\Bigr),\qquad
	(\tilde q,\delta_0)=\Bigl(\bar q,\ \frac d{\bar q}-\frac1\varrho\Bigr),
\end{equation}
respectively. We use the first pair for $Q_3$ and the second for $Q_4$.

For $Q_3$, note that
$\delta_0>0$ if and only if $\varrho>p_c$. Interpolating the first estimate of
Lemma~\ref{lem:var:pieces} with the second (complex interpolation
of $\mathbf B_\varrho$-valued Lebesgue spaces,
\cite[Theorem~5.1.2]{BerghLofstrom})
gives, for $0\le\eta\le1$,
\begin{equation}\label{eq:var:line}
	\|\mathcal A_jf\|_{L^{q_\eta}(\mathbf B_\varrho)}
	\lesssim2^{je(\eta)}\|f\|_{p_\eta},
\end{equation}
with $p_\eta,q_\eta,e(\eta)$ as in \eqref{eq:blockexp}. A direct
computation gives $1+\delta_0=d/\varrho'$, so that
$(1/p_\theta,1/q_\theta)=Q_3$, that is, $(p,q)=(p_c,d)$ in
Lemma~\ref{lem:block}.

For $Q_4$, note that $\delta_0>0$ if and only if
$\varrho>p_4$. We use the third estimate of
Lemma~\ref{lem:var:pieces} in place of the second, with the second pair
in \eqref{eq:qeps}.
Since $d/\bar q=\frac{d(d-1)}{(d+1)\varrho'}$, a direct computation gives
$1+\delta_0=\frac{d^2+1}{(d+1)\varrho'}$, so that
$(1/p_\theta,1/q_\theta)=Q_4$, that is, $(p,q)=(p_4,q_4)$.

\subsection{The localized bound}
We verify hypothesis \hyp{L} in its $L^\infty$ form \eqref{eq:Linfty},
using pointwise bounds for the kernels of the pieces.
Let $K_{j,t}$ be the convolution kernel of $A_tP_j$ and
$\mathcal K_j(z,t)=\chi_0(t)K_{j,t}(z)$. Fix a compact interval
$I_\chi\subset(1/4,8)$ containing the support of $\chi_0$.

\begin{lemma}\label{lem:kernel}
Let $d\ge2$. For $k\in\{0,1\}$ and every $L\ge1$,
\[
 |\partial_t^{k}\mathcal K_j(z,t)|\lesssim_L2^{j(1+k)}(1+2^j||z|-t|)^{-L}\ind_{I_\chi}(t).
\]
Consequently, for every cube $R$ of side length $\Delta$,
\begin{equation}\label{eq:cubekernel}
 \sup_z\int_\R|\partial_t^k\mathcal K_j(z,t)|\,dt\lesssim2^{jk},\qquad
 \sup_{x,t}\int_R|\partial_t^k\mathcal K_j(x-y,t)|\,dy\lesssim2^{jk}\Delta^{d-1}.
\end{equation}
\end{lemma}
\begin{proof}
The lemma is standard; we include the proof for the reader's convenience. For $j\ge1$, we write
		\[
		\mathcal K_j(z,t)
		=\int_{\mathbb S^{d-1}}
		2^{jd}\check\psi(2^j(z-t\omega))\,d\sigma(\omega)\chi_0(t).
		\]
		The product and chain rules and the rapid decay of $\check\psi$ give
		\[
		|\partial_t^k\mathcal K_j(z,t)|
		\lesssim_L
		2^{j(d+k)}
		\int_{\mathbb S^{d-1}}
		(1+2^j|z-t\omega|)^{-L-d}\,d\sigma(\omega)
		\ind_{I_\chi}(t).
		\]
		We split the sphere into the regions $2^j|z-t\omega|<1$ and
		$2^{i-1}\le2^j|z-t\omega|<2^i$ for $i\ge1$.
		The desired bound for $\mathcal K_j(z,t)$ follows from
		$|z-t\omega|\ge||z|-t|$ and the cap estimate
		$\sigma(\{\omega:|z-t\omega|<r\})\lesssim r^{d-1}$, which is
		valid for $t\in I_\chi$ and $r>0$.
		The case $j=0$ follows by a similar argument since the kernel is
		smooth and rapidly decreasing. Integrating in $t$ gives the
		first estimate in \eqref{eq:cubekernel}. For the second estimate,
		the cap estimate also gives
		$\sigma_{x,r}(R)
		\lesssim r^{d-1}\min\{1,(\Delta/r)^{d-1}\}
		\le\Delta^{d-1}$, where $\sigma_{x,r}$ is the surface measure on the sphere $\{y:|y-x|=r\}$.
		Integrating in polar coordinates about $x$, we obtain
		\[
		\int_R|\partial_t^k\mathcal K_j(x-y,t)|\,dy
		\lesssim
		2^{j(1+k)}\Delta^{d-1}
		\int_0^\infty(1+2^j|r-t|)^{-2}\,dr
		\lesssim2^{jk}\Delta^{d-1}.
		\]
		This completes the proof.
\end{proof}
The following lemma is standard; it follows from real interpolation (see, for example, \cite[Theorem~6.4.5]{BerghLofstrom}). We include a direct proof for the reader's convenience.
\begin{lemma}\label{lem:timeB}
Let $1<\tau<\infty$ and $F\in W^{1,\tau}(\R)$. Then
\[\|F\|_{\mathbf B_\tau}\lesssim_\tau\|F\|_\tau+\|F\|_\tau^{1-1/\tau}\|F'\|_\tau^{1/\tau}.\]
In particular, if $\lambda\ge1$,
then $\|F\|_{\mathbf B_\tau}\lesssim_\tau\lambda^{1/\tau}\|F\|_\tau+\lambda^{1/\tau-1}\|F'\|_\tau$.
\end{lemma}

\begin{proof} The second assertion follows from the first, since $a^{1-1/\tau}b^{1/\tau}\le a+b$ with $a=\lambda^{1/\tau}\|F\|_\tau$ and $b=\lambda^{1/\tau-1}\|F'\|_\tau$. We prove the first.

For $l\ge1$, dividing the multiplier of $\Lambda_l$ by $2\pi i\xi$
	gives a convolution kernel with $L^1$ norm $O(2^{-l})$, so
	$\|\Lambda_lF\|_\tau\lesssim 2^{-l}\|F'\|_\tau$.
	Young's convolution inequality also gives
	$\|\Lambda_lF\|_\tau\lesssim \|F\|_\tau$ for all $l\ge0$. If
	$\|F'\|_\tau\le\|F\|_\tau$,
	\[
	\|F\|_{\mathbf B_\tau}
	\lesssim\|F\|_\tau
	+\|F'\|_\tau\sum_{l\ge1}2^{-l(1-1/\tau)}
	\lesssim_\tau\|F\|_\tau.
	\]
	Otherwise, choose an integer $J\ge0$ such that
	$2^J\le\|F'\|_\tau/\|F\|_\tau<2^{J+1}$.
	We split the sum at $J$ and obtain
	\begin{align*}
		\|\Lambda_0F\|_\tau+\sum_{l\ge1}2^{l/\tau}\|\Lambda_lF\|_\tau
		&\lesssim
		\|F\|_\tau\sum_{l=0}^J2^{l/\tau}
		+\|F'\|_\tau\sum_{l>J}2^{-l(1-1/\tau)}\\
		&\lesssim_\tau
		\|F\|_\tau^{1-1/\tau}\|F'\|_\tau^{1/\tau}. \qedhere
	\end{align*}
\end{proof}
To verify the $L^\infty$ form of \hyp{L} in
Lemma~\ref{lem:block}, we establish the following localized estimate.
\begin{lemma}\label{lem:cubeB}
Let $d\ge2$ and $1<\varrho<\infty$. For every cube $R$ of side length $\Delta$ and
every measurable function $b$ with $|b|\le \ind_R$,
\[
 \sup_x\|\mathcal A_jb(x,\cdot)\|_{\mathbf B_\varrho}\lesssim
 2^j\Delta^d\min\{1,(2^j\Delta)^{-1/\varrho'}\}.
\]
\end{lemma}
\begin{proof}
Fix $x$ and set $F(t)=\mathcal A_jb(x,t)$. If $2^j\Delta\ge1$, then by
\eqref{eq:cubekernel}, for $k\in\{0,1\}$, we have
$\|\partial_t^kF\|_{L^\infty}\lesssim2^{jk}\Delta^{d-1}$ and
$\|\partial_t^kF\|_{L^1}\lesssim2^{jk}\Delta^d$. These two estimates imply
$\|\partial_t^kF\|_{L^\varrho}\lesssim2^{jk}\Delta^{d-1+1/\varrho}$.
Lemma~\ref{lem:timeB} with $\lambda=2^j$ gives
\[
 \|F\|_{\mathbf B_\varrho}\lesssim2^{j/\varrho}\Delta^{d-1+1/\varrho}
 =2^j\Delta^d(2^j\Delta)^{-1/\varrho'}.
\]
If $2^j\Delta\le1$, the first bound in Lemma~\ref{lem:kernel}
gives $\|\partial_t^k\mathcal K_j(z,\cdot)\|_{L^\varrho}\lesssim
2^{jk}2^{j(1-1/\varrho)}$, hence
$\sup_z\|\mathcal K_j(z,\cdot)\|_{\mathbf B_\varrho}\lesssim2^j$
by Lemma~\ref{lem:timeB} with $\lambda=2^j$, and Minkowski's inequality
gives $\|F\|_{\mathbf B_\varrho}\lesssim2^j\|b\|_1\le2^j\Delta^d$.
\end{proof}

In the proof above, if $2^j\Delta\ge1$, then
$\|F\|_\infty\lesssim\Delta^{d-1}$, which gives the gain
$(2^j\Delta)^{-1}$ compared with the trivial bound $2^j\Delta^d$.
Controlling the variation of $F$ in $t$ via the Besov norm costs
an additional factor $(2^j\Delta)^{1/\varrho}$, leaving the gain
$(2^j\Delta)^{-1/\varrho'}$.

\subsection{Proof of Theorems~\ref{thm:variation} and~\ref{thm:Q4}\itm{a}}\label{sec:proofQ3Q4}
\begin{proof}
We first prove Theorem~\ref{thm:variation}. Since $\Vrho$ decreases
in $\varrho$ and $p_c<2$, it suffices to take $p_c<\varrho\le2$.

Let $X=\mathbf B_\varrho$ and
$T_jf(x)=\mathcal A_jf(x,\cdot)$. For $f\in L^\varrho$, the function
$P_jf$ is smooth with bounded derivatives, so $x\mapsto T_jf(x)$ is
continuous into $W^{2,\varrho}(\R)\hookrightarrow X$, and hence strongly
measurable. We can apply Lemma~\ref{lem:block} with $a=\varrho$ and
$(\tilde q,\delta_0)$ as in \eqref{eq:qeps} for $Q_3$,
since \hyp{I} follows from the second estimate of
Lemma~\ref{lem:var:pieces}, and \hyp{L} holds in its $L^\infty$ form
\eqref{eq:Linfty} with $\varepsilon_0=1/\varrho'$ by Lemma~\ref{lem:cubeB}.
By the computation after \eqref{eq:var:line}, we obtain
\begin{equation}\label{eq:BesovLorentz}
	\bigl\|\,\|\mathcal Af(x,\cdot)\|_{\mathbf B_\varrho}
	\bigr\|_{L^{d,p_c}}
	\lesssim\|f\|_{L^{p_c,1}},
	\qquad f\in L^\varrho\cap L^{p_c,1}.
\end{equation}
For $f\in\mathcal S$, \eqref{eq:var:embed} gives the same bound
for $\Vrho Af$.

The proof of Theorem~\ref{thm:Q4}\itm{a} is similar. We take $p_4<\varrho\le2$ and choose
$(\tilde q,\delta_0)$ as in \eqref{eq:qeps} for $Q_4$.
Now \hyp{I} follows from the third estimate of
Lemma~\ref{lem:var:pieces}, and \hyp{L} holds as before, since its
$L^\infty$ form does not involve $a$, $\tilde q$ or $\delta_0$.
The same argument gives the desired estimate with $(p_c,d)$
replaced by $(p_4,q_4)$.

Let $(p,q)=(p_c,d)$ or $(p_4,q_4)$. By density, $\Vrho A$ extends
continuously from $\mathcal S$ to $L^{p,1}$. For bounded $f$ with support
of finite measure, the extension agrees almost everywhere with the
$\varrho$-variation of $t\mapsto A_tf(x)$ over $I$. Indeed, choose $f_n\in\mathcal S$ with
$\|f_n-f\|_{L^{p,1}}\le2^{-n}$ and $f_n\to f$ in $L^2$. By
\eqref{eq:var:embed}, \eqref{eq:BesovLorentz} and the $L^2$ boundedness of
$M_{\loc}$ for $d\ge3$, a subsequence satisfies $A_tf_n(x)\to A_tf(x)$
uniformly in $t\in I$ for almost every $x$. Since the variation is lower
semicontinuous under pointwise convergence, the Fatou property gives
$\|\Vrho A(f_n-f)\|_{L^{q,p}}\lesssim2^{-n}$, and the claim follows.
\end{proof}

\section{Strong type at \texorpdfstring{$Q_4$}{Q4}: the general scheme}\label{sec:strongP4}

In this section we show that strong type at $Q_4$ follows from two estimates for the
Littlewood--Paley pieces of $A_tf$: a bound for single pieces at some
variation exponent $\varrho_0$, and a bilinear bound with decay at some
exponent $\varrho_1$ (Proposition~\ref{prop:X}). Throughout, $d\ge2$, and $P_j$, $\widetilde P_j$ are as in
Section~\ref{sec:lemma}.

\subsection{A sufficient condition for strong type}
We first introduce some notation. Let $\chi_0$, $\mathcal A_j$ and $\Lambda_l$ be as in Section~\ref{sec:variation}. For $j\ge1$, $k\in\{0,1\}$ and $f\in\mathcal S$, we put
\[
\mathcal A^{(k)}_jf(x,t)=2^{-jk}\partial_t^k\mathcal A_jf(x,t),
\]
and regard it as a function of $t$ for fixed $x$. Since $\chi_0=1$ in a neighborhood of $I$, we have
$\mathcal A^{(k)}_jf(x,t)=2^{-jk}\partial_t^kA_tP_jf(x)$
for $t\in I$.

For $m\ge0$, let $\D_m$ denote the collection
of dyadic intervals of length $2^{-m}$ in $\R$. For $J\in\D_m$, let $J^*$ be the union of $J$ and its two neighbors.
For $0<s<\infty$, $m\ge0$, and a function $g$ on $I$, define
\[
\mathcal N^s_m(g)=\Bigl(\sum_{J\in\D_m}\sup_{J^*\cap I}|g|^s\Bigr)^{1/s},
\]
where a supremum over the empty set is $0$.
\begin{proposition}\label{prop:X}
	Let $d\ge2$, $1<p\le q<\infty$, and let $m\in\{2,3\}$ satisfy
	$\max\{2,p\}\le m\le q$. Let $\varrho\ge m$ and $0<\varrho_0<\varrho<\varrho_1<\infty$.
	Assume that the following estimates hold uniformly in $j,j'\ge1$:
	\begin{enumerate}[label=\textup{(\Alph*)},leftmargin=2.5em,itemsep=2pt]
		\item[\textup{(S)}]\phantomsection\label{hyp:S}for $k\in\{0,1\}$,
		\[
		\|\mathcal N^{\varrho_0}_j(\mathcal A^{(k)}_jf)\|_{L^q}\lesssim\|f\|_{L^p};
		\]
		\item[\textup{(B)}]\phantomsection\label{hyp:B}there is $\delta>0$ such that for $k\in\{0,1\}$ and
		$j\ge j'$,
		\[
		\|\mathcal N^{\varrho_1/2}_{j'}(\mathcal A^{(k)}_jf\,\mathcal A^{(k)}_{j'}g)\|_{L^{q/2}}
		\lesssim2^{-\delta(j-j')}\|f\|_{L^p}\|g\|_{L^p}.
		\]
	\end{enumerate}
	Then $\Vrho A$ is bounded from $L^p(\R^d)$ to $L^q(\R^d)$. If, in addition,
	$(\frac1p,\frac1q)\in\mathcal T$ is not a vertex of $\mathcal T$, then so is $M_{\loc}$.
\end{proposition}
We next record some elementary properties of $\mathcal N^s_m$
that will be used in the following subsections. For all $s>0$ and $m\le m'$,
\begin{equation}\label{eq:CS}
	\mathcal N^{s/2}_m(bc)\le\mathcal N^s_m(b)\,\mathcal N^s_m(c),\qquad
	\mathcal N^s_m(b)\le3^{1/s}\mathcal N^s_{m'}(b).
\end{equation}
The first inequality follows from the Cauchy--Schwarz inequality in the sum over $J$.
For the second, for each $J\in\D_m$, the set $J^*\cap I$
is covered by the sets $J'^*\cap I$ with $J'\in\D_{m'}$
satisfying $J'\subset J^*$.
Summing over $J\in\D_m$ gives the second inequality,
since each $J'\in\D_{m'}$ satisfies $J'\subset J^*$
for at most three choices of $J\in\D_m$. Moreover $\mathcal N^{s'}_m\le\mathcal N^s_m$ for
$s\le s'$. Finally, for $0<s_0<s<s_1<\infty$,
H\"older's inequality for sequences gives
\begin{equation}\label{eq:logconv}
	\mathcal N^s_m(g)\le\mathcal N^{s_0}_m(g)^{1-\theta}\,\mathcal N^{s_1}_m(g)^{\theta},
\end{equation}
where $\frac1s=\frac{1-\theta}{s_0}+\frac\theta{s_1}$.

\subsection{Two auxiliary lemmas}
To prove endpoint bounds for the maximal function, Lee and Zhao use
the inequality
$\sup_t|\sum_jb_j|^2\le\sum_{j,j'}\sup_t|b_jb_{j'}|$;
see \cite[Lemma~2.3]{LeeZhao}.
We establish a variational analogue in Lemma~\ref{lem:det},
which will be used for $d\ge3$.

\begin{lemma}\label{lem:det}
	Let $\varrho\ge2$, $N\ge1$, $a_1,\dots,a_N\in C^1(I)$, and
	$a=\sum_{j=1}^Na_j$. Then
	\[
	\Vrho(a)^2\le6\sum_{j,j'=1}^N\Bigl[\mathcal N^{\varrho/2}_{\min(j,j')}(a_ja_{j'})
	+2^{-|j-j'|(1-\frac2\varrho)}\mathcal N^{\varrho/2}_{\min(j,j')}(\tilde a_j\tilde a_{j'})\Bigr],
	\]
	where $\tilde a_j=2^{-j}\frac{d}{dt}a_j$.
\end{lemma}

\begin{proof}
	Fix an arbitrary partition $t_0<t_1<\dots<t_n$ of $I$.
	Let $I_i=[t_i,t_{i+1}]$, and let $k_i\ge0$ be the integer
	with $2^{-k_i-1}<|I_i|\le2^{-k_i}$. We decompose $a=a^{\mathrm{lo}}_i+a^{\mathrm{hi}}_i$, where
	\[a^{\mathrm{lo}}_i=\sum_{j\le k_i}a_j, \quad
	a^{\mathrm{hi}}_i=\sum_{j>k_i}a_j.\]
	The low-frequency part is estimated through its derivative and the high-frequency part through its values at the endpoints. By the
	mean value theorem,
	\[
	|a(t_{i+1})-a(t_i)|\le|I_i|\sup_{I_i}\Bigl|\frac{d}{dt}a^{\mathrm{lo}}_i\Bigr|+|a^{\mathrm{hi}}_i(t_i)|+|a^{\mathrm{hi}}_i(t_{i+1})|.
	\]
	We square both sides, use $(x+y+z)^2\le3(x^2+y^2+z^2)$, and expand each square by means of the inequality
	$\sup_t|\sum_jb_j(t)|^2\le\sum_{j,j'}\sup_t|b_j(t)b_{j'}(t)|$. This gives
	\[
	|a(t_{i+1})-a(t_i)|^2\le3\sum_{j,j'}\bigl(X^{jj'}_i+Y^{jj'}_i+Z^{jj'}_i\bigr),
	\]
	where
	\begin{gather*}
		X^{jj'}_i=\ind_{\{k_i\ge\max(j,j')\}}|I_i|^2\,2^{j+j'}\sup_{I_i}|\tilde a_j\tilde a_{j'}|,\\
		Y^{jj'}_i=\ind_{\{k_i<\min(j,j')\}}|a_ja_{j'}|(t_i),
	\end{gather*}
	and $Z^{jj'}_i$ is
	defined as $Y^{jj'}_i$ with $t_{i+1}$ in place of $t_i$. Since
	$\varrho/2\ge1$, Minkowski's inequality in $\ell^{\varrho/2}_i$ gives
	\[
	\Bigl(\sum_i|a(t_{i+1})-a(t_i)|^\varrho\Bigr)^{2/\varrho}
	\le3\sum_{j,j'}\bigl(\|X^{jj'}\|_{\ell^{\varrho/2}}+\|Y^{jj'}\|_{\ell^{\varrho/2}}
	+\|Z^{jj'}\|_{\ell^{\varrho/2}}\bigr).
	\]

	To estimate these three terms, fix $(j,j')$ and write
	\[m=\min(j,j'), \quad M=\max(j,j').\]
		If $Y_i^{jj'}\ne0$, then $|I_i|>2^{-k_i-1}\ge2^{-m}$.
	Since the intervals $I_i$ have disjoint interiors, each
	$J\in\D_m$ contains at most one left endpoint $t_i$
	with $Y_i^{jj'}\ne0$.
	Hence $\|Y^{jj'}\|_{\ell^{\varrho/2}}\le\mathcal N^{\varrho/2}_m(a_ja_{j'})$,
	and likewise for $Z^{jj'}$.

	If $X_i^{jj'}\ne0$, then
	$|I_i|\le2^{-k_i}\le2^{-M}\le2^{-m}$.
	Fix $J\in\D_m$ and consider the indices $i$ with $X^{jj'}_i\ne0$
	and $t_i\in J$. For these $i$, $I_i\subset J^*$, the intervals $I_i$
	have disjoint interiors and are contained in an interval
	of length $2^{1-m}$, and, since $j+j'=M+m$, $X^{jj'}_i\le|I_i|^22^{M+m}\sup_{J^*\cap I}|\tilde a_j\tilde a_{j'}|$.
	Using $|I_i|^\varrho\le2^{-M(\varrho-1)}|I_i|$, we obtain
	\[
	\sum_{t_i\in J}\bigl(|I_i|^22^{M+m}\bigr)^{\varrho/2}
	\le2^{(M+m)\varrho/2}\,2^{-M(\varrho-1)}\sum_{t_i\in J}|I_i|
	\le2\cdot2^{-(M-m)(\frac\varrho2-1)},
	\]
	where the sums are over these $i$.
	Therefore
	\[
	\|X^{jj'}\|_{\ell^{\varrho/2}}\le2^{2/\varrho}2^{-(M-m)(1-\frac2\varrho)}\mathcal N^{\varrho/2}_m(\tilde a_j\tilde a_{j'}).
	\]

	Since $M-m=|j-j'|$ and $2^{2/\varrho}\le2$, combining the
	estimates for $X^{jj'}$, $Y^{jj'}$ and $Z^{jj'}$ and taking
	the supremum over partitions proves the lemma.
\end{proof}

For $d=2$, we also need a cubic analogue
(Lemma~\ref{lem:cubic}), corresponding to the cubic expansion
in \cite[Lemma~2.3]{LeeZhao}.

\begin{lemma}\label{lem:cubic}
	Let $\varrho\ge3$, $N\ge1$, $a_1,\dots,a_N\in C^1(I)$, and
	$a=\sum_{j=1}^Na_j$. Then
	\[
	\Vrho(a)^3\le108\sum_{1\le j_1\le j_2\le j_3\le N}
	\Bigl[\mathcal N^{\varrho/2}_{j_1}(a_{j_1}a_{j_3})\mathcal N^\varrho_{j_1}(a_{j_2})
	+\mathcal N^{\varrho/2}_{j_1}(\tilde a_{j_1}\tilde a_{j_3})\mathcal N^\varrho_{j_1}(\tilde a_{j_2})\Bigr],
	\]
	where $\tilde a_j=2^{-j}\frac{d}{dt}a_j$ as in Lemma~\ref{lem:det}.
\end{lemma}
\begin{proof}
	We follow the proof of Lemma~\ref{lem:det}, with cubes in place of
	squares. Expanding the cube at a fixed $t$, and noting that each
	nondecreasing triple arises from at most $6$ ordered triples, we get
	\[
	\sup_t\Bigl(\sum_j|b_j(t)|\Bigr)^3\le6\sum_{j_1\le j_2\le j_3}
	\sup_t|b_{j_1}(t)b_{j_3}(t)|\,\sup_t|b_{j_2}(t)|.
	\]
	With $(x+y+z)^3\le9(x^3+y^3+z^3)$ and Minkowski's inequality in
	$\ell^{\varrho/3}_i$, this gives
	\[
	\Bigl(\sum_i|a(t_{i+1})-a(t_i)|^\varrho\Bigr)^{3/\varrho}
	\le54\sum_{j_1\le j_2\le j_3}
	\bigl(\|X^{\mathbf j}\|_{\ell^{\varrho/3}}
	+\|Y^{\mathbf j}\|_{\ell^{\varrho/3}}
	+\|Z^{\mathbf j}\|_{\ell^{\varrho/3}}\bigr),
	\]
	where $\mathbf j=(j_1,j_2,j_3)$ and
	\begin{align*}
		X_i^{\mathbf j}
		&=\ind_{\{k_i\ge j_3\}}|I_i|^32^{j_1+j_2+j_3}
		\sup_{I_i}|\tilde a_{j_1}\tilde a_{j_3}|
		\sup_{I_i}|\tilde a_{j_2}|,\\
		Y_i^{\mathbf j}
		&=\ind_{\{k_i<j_1\}}|a_{j_1}a_{j_2}a_{j_3}|(t_i),
	\end{align*}
	and $Z_i^{\mathbf j}$ is defined as $Y_i^{\mathbf j}$
	with $t_{i+1}$ in place of $t_i$.

	 Let
	$S_J=\sup_{J^*\cap I}|a_{j_1}a_{j_3}|$ and
	$U_J=\sup_{J^*\cap I}|a_{j_2}|$ for $J\in\D_{j_1}$,
	and define $\tilde S_J,\tilde U_J$ in the same way with
	$\tilde a$. As in Lemma~\ref{lem:det}, each $J\in\D_{j_1}$
	contains at most one $t_i$ with $Y_i^{\mathbf j}\ne0$,
	so H\"older's inequality with
	$\frac3\varrho=\frac2\varrho+\frac1\varrho$ gives
	\[
	\|Y^{\mathbf j}\|_{\ell^{\varrho/3}}
	\le\|S\|_{\ell^{\varrho/2}}\|U\|_{\ell^\varrho}
	=\mathcal N^{\varrho/2}_{j_1}(a_{j_1}a_{j_3})
	\mathcal N^\varrho_{j_1}(a_{j_2}),
	\]
	and likewise for $Z^{\mathbf j}$. For $X^{\mathbf j}$,
	we fix $J\in\D_{j_1}$, consider the indices $i$ with
	$X_i^{\mathbf j}\ne0$ and $t_i\in J$ as in
	Lemma~\ref{lem:det}, and use
	$|I_i|^\varrho\le2^{-j_3(\varrho-1)}|I_i|$. This gives
	\[
	\sum_{t_i\in J}(X_i^{\mathbf j})^{\varrho/3}
	\le2(\tilde S_J\tilde U_J)^{\varrho/3}2^E
	\]
	with
	$E=\frac\varrho3(j_1+j_2-2j_3)+(j_3-j_1)
	\le-(j_3-j_1)\bigl(\frac\varrho3-1\bigr)\le0$. Hence,
	\[
	\|X^{\mathbf j}\|_{\ell^{\varrho/3}}
	\le2^{3/\varrho}
	\mathcal N^{\varrho/2}_{j_1}(\tilde a_{j_1}\tilde a_{j_3})
	\mathcal N^\varrho_{j_1}(\tilde a_{j_2}).
	\]
	Since $2^{3/\varrho}\le2$, this proves the lemma.
\end{proof}

\subsection{Reduction to mixed-norm estimates}\label{sec:mixed}
We reduce $L^q$ estimates for $\mathcal N^s_j(\mathcal A_j^{(k)}f)$
to mixed-norm estimates for $\mathcal A_jf$.
We begin with an estimate for functions with compact Fourier support.

\begin{lemma}\label{lem:blockB}
	Let $1\le\tau\le s<\infty$, $C\ge1$, $m\ge0$ and $\lambda\ge2^m$.
	Suppose that $H\in L^\tau(\R)$ and
	$\widehat H$ is supported in an interval of length at most $C\lambda$.
	Set
	\[
	\mathcal G^s_m(H)
	=\Bigl(\sum_{J\in\D_m}\sup_{J^*}|H|^s\Bigr)^{1/s}.
	\]
	Then
	\[
	\mathcal G^s_m(H)
	\lesssim_{C,\tau,s}\lambda^{1/\tau}\|H\|_{L^\tau(\R)}.
	\]
\end{lemma}

\begin{proof}
	Since $|H|$ is unchanged by modulation, we may assume that $\widehat H$ is
	supported in $[-C\lambda/2,C\lambda/2]$. Choose $K\in\mathcal S(\R)$, depending only on $C$,
	such that $\widehat K=1$ on $[-C/2,C/2]$, and set
	$K_\lambda=\lambda K(\lambda\,\cdot)$.
	The Fourier support assumption gives $H=K_\lambda*H$.
	By H\"older's inequality,
	\[
	|H(t)|^\tau
	\lesssim\int_{\R}|H(v)|^\tau|K_\lambda(t-v)|\,dv.
	\]
	Note that for $t\in J^*$,
	\[
	|K_\lambda(t-v)|\lesssim_N\lambda w_J(v),
	\qquad
	w_J(v)=(1+\lambda\operatorname{dist}(v,J^*))^{-N}.
	\]
	For each $v$, there are $O(k+1)$ intervals
	$J\in\D_m$ with $\operatorname{dist}(v,J^*)\le k/\lambda$;
	here we use $2^{-m}\ge\lambda^{-1}$.
	It follows that $\sum_Jw_J(v)\lesssim1$.
	Since $s\ge\tau$, these bounds give
	\[
	\mathcal G^s_m(H)
	\le\mathcal G^\tau_m(H)
	\lesssim
	\Bigl(\lambda\int_{\R}|H(v)|^\tau
	\sum_Jw_J(v)\,dv\Bigr)^{1/\tau}
	\lesssim\lambda^{1/\tau}\|H\|_\tau. \qedhere
	\]
\end{proof}
We now apply Lemma~\ref{lem:blockB} to the time-frequency
pieces of $\mathcal A_jf$.
\begin{lemma}\label{lem:mixed}
	Let $1\le p\le q<\infty$, $1\le s<\infty$, and $c\in\R$. Suppose that
	$\|\mathcal A_jf\|_{L^q(L^s)}\le C2^{-jc}\|f\|_{L^p}$ for all $j\ge1$ and
	$f\in\mathcal S$. Then, for $k\in\{0,1\}$ and $j\ge1$,
	\[
	\bigl\|\mathcal N^s_j\bigl(\mathcal A^{(k)}_jf\bigr)\bigr\|_{L^q}\lesssim\bigl(C2^{j(1/s-c)}+1\bigr)\|f\|_{L^p}.
	\]
\end{lemma}

\begin{proof}
		We write $\mathcal A_jf=\sum_{l\ge0}\Lambda_l\mathcal A_jf$; since $s\ge1$,
	$\mathcal N^s_j$ is subadditive.

    We first consider terms with $|l-j|\le10$. The Fourier transform in $t$ of
	$H_l=2^{-jk}\partial_t^k\Lambda_l\mathcal A_jf(x,\cdot)$ is supported in
	$\{|\xi|\le2^{l+1}\}$, and $2^{-jk}\partial_t^k\Lambda_l$ is bounded on
	$L^s(\R)$ uniformly in $l$ with $|l-j|\le10$. Since $2^{l+2}\le2^{12}\cdot2^j$,
	Lemma~\ref{lem:blockB} with $\lambda=2^j$, $m=j$ and $\tau=s$ gives
	\[
	\mathcal N^s_j(H_l)\le\mathcal G^s_j(H_l)\lesssim2^{j/s}\|\mathcal A_jf(x,\cdot)\|_{L^s(\R)}.
	\]
	Taking the $L^q$ norm in $x$ gives the bound $C2^{j(1/s-c)}\|f\|_p$ for
	each $l$.

	We now turn to the terms with $|l-j|>10$. The kernel $K_{j,l}$ of
	$\Lambda_l\mathcal A_j$ satisfies
	$|K_{j,l}(y,t)|\lesssim_N(1+|y|+|t|)^{-N}\min\{2^{-jN},2^{-lN}\}$, by integration by parts in the integral defining $K_{j,l}$. Since $\partial_t^k$ multiplies the
	integrand by $(i\xi)^k$ with $|\xi|\lesssim2^l$, the same argument gives this bound for
	$\partial_t^kK_{j,l}$ with an additional factor $2^{lk}$. Hence
	\[
	\sup_t|2^{-jk}\partial_t^k\Lambda_l\mathcal A_jf(x,t)|
	\lesssim\min\{2^{-jN},2^{-lN}\}2^{lk}\,(1+|\cdot|)^{-N}*|f|(x).
	\]
	Only
	$O(2^j)$ intervals $J\in\D_j$ have $J^*\cap I\ne\emptyset$, so
	$\mathcal N^s_j(2^{-jk}\partial_t^k\Lambda_l\mathcal A_jf)$
	is bounded by $2^{j/s}$ times the right-hand side of the
	preceding estimate. Young's
	inequality, which applies since $p\le q$, and summation over $l$ give the
	bound $\lesssim\|f\|_p$.
\end{proof}

\subsection{Proof of Proposition~\ref{prop:X}}
	We first combine \hyp{S} and \hyp{B} to obtain a bilinear estimate at the exponent $\varrho$. Let
	$\theta\in(0,1)$ be given by
	\[\frac1\varrho=\frac{1-\theta}{\varrho_0}+\frac\theta{\varrho_1}.\] Let
	$j\ge j'\ge1$, $k\in\{0,1\}$, $b=\mathcal A^{(k)}_jf$ and $c=\mathcal A^{(k)}_{j'}g$. By
	\eqref{eq:CS}, H\"older's inequality in $x$ and \hyp{S}, we have
	\[
	\|\mathcal N^{\varrho_0/2}_{j'}(bc)\|_{q/2}\lesssim\|f\|_p\|g\|_p.
	\]
	By \eqref{eq:logconv} and H\"older's inequality in $x$ with exponents $\frac1{1-\theta}$ and $\frac1\theta$,
	$\|\mathcal N^{\varrho/2}_{j'}(bc)\|_{q/2}\le\|\mathcal N^{\varrho_0/2}_{j'}(bc)\|_{q/2}^{1-\theta}
		\|\mathcal N^{\varrho_1/2}_{j'}(bc)\|_{q/2}^{\theta}$. Combining this with the preceding bound and \hyp{B}, we obtain
	\begin{equation}\label{eq:interp}
		\|\mathcal N^{\varrho/2}_{j'}(bc)\|_{q/2}\lesssim2^{-\theta\delta(j-j')}\|f\|_p\|g\|_p.
	\end{equation}
	We also record the following single-piece estimate. For $j_1\le j_2$, \eqref{eq:CS} and
	$\mathcal N^\varrho\le\mathcal N^{\varrho_0}$ give
	\[
	\mathcal N^\varrho_{j_1}(\mathcal A^{(k)}_{j_2}f)\lesssim \mathcal N^{\varrho_0}_{j_2}(\mathcal A^{(k)}_{j_2}f),
	\]
	whose $L^q$ norm is $\lesssim\|f\|_p$ by \hyp{S}.

	We now prove the $L^p\to L^q$ bound for $\Vrho A$.
	Let $f\in\mathcal S$. We first bound the low-frequency part $\Vrho AP_0f$. For $t\in I$, the kernel of
	$\partial_tA_tP_0$ is bounded by
	$K(y)=C_N(1+|y|)^{-N}$.
	Since
	$\Vrho AP_0f\le\int_I|\partial_tA_tP_0f|\,dt$,
	Minkowski's and Young's inequalities give
	$\|\Vrho AP_0f\|_q\lesssim\|f\|_p$.

	We turn to the high-frequency part. Fix $x$, let $N\ge1$, and apply
	Lemma~\ref{lem:det} ($m=2$) or Lemma~\ref{lem:cubic} ($m=3$) to
	$a_j=\mathcal A^{(0)}_jf(x,\cdot)$, $1\le j\le N$, so that $\tilde a_j=\mathcal A^{(1)}_jf(x,\cdot)$;
	in Lemma~\ref{lem:det} we bound the factor $2^{-|j-j'|(1-2/\varrho)}$ by $1$
	and use the symmetry in $j,j'$. Thus we obtain
	\[
	\Vrho\Bigl(\sum_{j=1}^N a_j\Bigr)^2
	\lesssim
	\sum_{j_1\le j_2}
	\Bigl[
	\mathcal N^{\varrho/2}_{j_1}(a_{j_1}a_{j_2})
	+\mathcal N^{\varrho/2}_{j_1}(\tilde a_{j_1}\tilde a_{j_2})
	\Bigr]
	\]
	for $m=2$, and
	\[
	\Vrho\Bigl(\sum_{j=1}^N a_j\Bigr)^3
	\lesssim
	\sum_{ j_1\le j_2\le j_3}
	\Bigl[\mathcal N^{\varrho/2}_{j_1}(a_{j_1}a_{j_3})
	\mathcal N^\varrho_{j_1}(a_{j_2})+
	\mathcal N^{\varrho/2}_{j_1}(\tilde a_{j_1}\tilde a_{j_3})
	\mathcal N^\varrho_{j_1}(\tilde a_{j_2})
	\Bigr]
	\]
	for $m=3$. We take the $L^{q/m}$ norm in $x$, which is
	a norm since $m\le q$, and use H\"older's inequality with
	$\frac mq=\frac2q+\frac{m-2}q$. Applying \eqref{eq:interp} and the preceding single-piece
	estimate to the inputs $\widetilde P_jf$, and using $P_j=P_j\widetilde P_j$, we obtain, with
	$\beta_j=\|\widetilde P_jf\|_p$,
	\[
	\Bigl\|\Vrho\Bigl(\sum_{j\le N}a_j\Bigr)\Bigr\|_q^m\lesssim
	\sum_{j_1\le\dots\le j_m}2^{-\theta\delta(j_m-j_1)}\prod_{i=1}^m\beta_{j_i}
	\lesssim\sum_j\beta_j^m\lesssim\|f\|_p^m.
	\]
	For the second inequality, we write $j_{i+1}=j_i+u_i$, sum over $u_1,\dots,u_{m-1}\ge0$, and apply H\"older's inequality in $j_1$. For the third inequality we use $\|\beta\|_{\ell^m}\le\|\beta\|_{\ell^{\max\{2,p\}}}$,
	which holds since $m\ge\max\{2,p\}$, and $\|\beta\|_{\ell^{\max\{2,p\}}}\lesssim\|f\|_p$,
	which is Lemma~\ref{lem:LPsum} with $\tau=p$.

	Finally, since $\Vrho$ is
	subadditive,
	\[
	\Vrho Af(x)\le \Vrho AP_0f(x)+\Vrho\Bigl(\sum_{j\le N}a_j\Bigr)+\Vrho\Bigl(\sum_{j>N}a_j\Bigr),
	\]
	and the last term is at most $\int_I|\partial_t\sum_{j>N}A_tP_jf(x)|\,dt$, which
	tends to $0$ uniformly in $x$ as $N\to\infty$. Letting $N\to\infty$ and
	applying Fatou's lemma, we obtain $\|\Vrho Af\|_q\lesssim\|f\|_p$ for
	$f\in\mathcal S$.

    The same bound for $M_{\loc}$ follows from Lemma~\ref{lem:A1}.

	Both estimates extend to $L^p$ by density.
	The agreement of these extensions with the operators defined
	by spherical averages follows by an approximation argument
	analogous to that at the end of the proof of
	Theorems~\ref{thm:variation} and~\ref{thm:Q4}\itm{a}.
	We omit the details. \qed

\begin{remark}\label{rem:barrier}
	In Proposition~\ref{prop:X}, the condition $\varrho\ge m$ enters only through
	Lemmas~\ref{lem:det} and~\ref{lem:cubic}, which use Minkowski's inequality
	in $\ell^{\varrho/m}$. The remaining hypotheses concern linear and bilinear
	estimates for the pieces. The scheme therefore gives no information for
	$p_4<\varrho<2$ when $d\ge3$, or for $\frac52<\varrho<3$ when $d=2$, whatever
	estimates for the pieces are available.
\end{remark}

\section{Proof of Theorem~\ref{thm:Q4}\texorpdfstring{\itm{b}}{(b)}}\label{sec:dge3}
Throughout this section, $d\ge3$ and
$r_d=\frac{d+1}{d-1}$. We verify hypotheses \hyp{B} and
\hyp{S} of Proposition~\ref{prop:X} with $m=2$.

We first recall the half-wave expansion
\cite[(7.1), (7.2)]{LeeZhao}, which allows us to apply
estimates for $U_\pm(t)=e^{\pm it|D|}$ to
$\mathcal A_j^{(k)}f$. For $j\ge1$, $\lambda=2^j$,
$k\in\{0,1\}$ and $t\in I$, we have
\begin{equation}\label{eq:halfwave}
	\mathcal A^{(k)}_jf(\cdot,t)
	=\lambda^{-\frac{d-1}2}\sum_\pm\sum_{n\in\mathbb Z}
	e^{2\pi int/T_0}\,
	U_\pm(t)a^{(k)}_{\pm,\lambda,n}(D)P_jf,
\end{equation}
where $T_0$ is a fixed period, and for $1\le p\le\infty$, $\|a^{(k)}_{\pm,\lambda,n}(D)P_j\|_{L^p\to L^p}\lesssim_N(1+|n|)^{-N}$ for every $N$. For $k=0$, this is obtained by writing
$A_tP_j$ as a sum of half-wave operators with amplitudes $a_{\pm,\lambda}(t,\xi)$
and expanding $\chi(t)a_{\pm,\lambda}(t,\xi)$ in a Fourier series in $t$, where
$\chi\in C_c^\infty(\R)$ equals $1$ on $I$. For $k=1$, the amplitudes are
$\pm i\frac{|\xi|}\lambda a_{\pm,\lambda}+\lambda^{-1}\partial_ta_{\pm,\lambda}$, which
satisfy the same symbol bounds on the support of $P_j$.

Write $U=U_+$ and $Uh(x,t)=U(t)h(x)$.
To handle the negative half-wave, we use
$|U_-(t)g|=|U(t)\bar g|$.
Here $\|\bar g\|_p=\|g\|_p$, and the Fourier support
of $\bar g$ is the reflection of that of $g$ through
the origin \cite[Remark~2.5]{LeeZhao}.

\subsection{The bilinear estimate}
We verify hypothesis \hyp{B} of Proposition~\ref{prop:X} by adapting the
bilinear argument of \cite[Section~4]{LeeZhao}, which is based on Tao's
bilinear restriction theorem for the cone \cite{Tao2001}. We use
the following facts from \cite{LeeZhao}. Let
\[ s_c=\frac d{d+1}, \quad \alpha_d=\frac{d-1}2-s_c, \quad \vartheta_d=\frac{2(d+1)}{d^2+1},\] so that $1-\vartheta_d=\vartheta_d\alpha_d$,
$\frac1{p_4}=1-\frac{\vartheta_d}2$ and $\frac2{q_4}=\frac{\vartheta_d}{r_d}$.
\begin{enumerate}[label=(L\arabic*),leftmargin=3em]
\item\label{L1} (Shell decomposition, \cite[Section~4.4]{LeeZhao}.) Let
 $\lambda\ge\mu\ge2$, and let $f_\lambda$ and $g_\mu$ have Fourier
 transforms supported in $\{|\xi|\sim\lambda\}$ and $\{|\xi|\sim\mu\}$.
 Then $f_\lambda=\sum_\nu f_{\lambda,\nu}$, a sum of $O(\lambda/\mu)$ functions
 whose Fourier transforms are supported in shells of width $\mu$, with
 $\sum_\nu\|f_{\lambda,\nu}\|_2^2\lesssim\|f_\lambda\|_2^2$, and for each $x$ the
 Fourier transform (in the sense of tempered distributions) in $t$ of $Uf_{\lambda,\nu}(x,\cdot)\,Ug_\mu(x,\cdot)$ is
 supported in an interval of length $O(\mu)$.
\item\label{L2} (Space-time estimate.) The bilinear estimate \cite[(4.4)]{LeeZhao} on
 $\R^{d+1}$, Minkowski's inequality and the Cauchy--Schwarz inequality in
 $\nu$ give, for every $0<\gamma_d<\frac1{d+1}$, in the setting of \ref{L1},
 \[
  \Bigl\|\mu^{1/r_d}\sum_\nu\|Uf_{\lambda,\nu}\,Ug_\mu\|_{L^{r_d}_t(\R)}\Bigr\|_{L^{r_d}_x}
  \lesssim(\lambda\mu)^{s_c}(\mu/\lambda)^{\gamma_d}\|f_\lambda\|_2\|g_\mu\|_2.
 \]
 This is the chain of inequalities leading to \cite[(4.5)]{LeeZhao}.\footnote{Indeed, the first step in \cite[(4.5)]{LeeZhao} is
 \[\sup_t|Uf_{\lambda}\,Ug_\mu|\lesssim \mu^{1/r_d}\sum_\nu\|Uf_{\lambda,\nu}\,Ug_\mu\|_{L^{r_d}_t(\R)},\]
 which follows from Bernstein's inequality and Minkowski's inequality.}
\end{enumerate}

In the next proposition, $\mathcal N^{\varrho/2}_{j'}(bc)$ is taken for each
fixed $x$ in the variable $t\in I$, and is then a function of $x$.

\begin{proposition}\label{prop:bil}
Let $\varrho\ge2r_d$, let $0<\gamma_d<\frac1{d+1}$, and let $j\ge j'\ge1$,
$\lambda=2^j$, $\mu=2^{j'}$. Let $k\in\{0,1\}$ and
$(b,c)=(\mathcal A^{(k)}_jf,\mathcal A^{(k)}_{j'}g)$. Then
\[
 \|\mathcal N^{\varrho/2}_{j'}(bc)\|_{L^{q_4/2}}\lesssim(\mu/\lambda)^{\vartheta_d\gamma_d}\|f\|_{L^{p_4}}\|g\|_{L^{p_4}}
\]
with implicit constant independent of $j,j'$.
\end{proposition}

\begin{proof}
\emph{The $L^1\times L^1\to L^\infty$ bound.} By Lemma~\ref{lem:kernel}, for $i\ge1$, the kernels $K_{i,t}$ of
$A_tP_i$ and of $2^{-i}\partial_tA_tP_i$ satisfy
\begin{equation}\label{eq:kernel decay}
    |K_{i,t}(z)|\lesssim_N2^i(1+2^i||z|-t|)^{-N},\qquad t\in I.
\end{equation}
Hence
$\sup_{t\in I}|b|\lesssim\lambda\|f\|_1$. Since
$
 \mathcal N^{\varrho/2}_{j'}(bc)\le\sup_{t\in I}|b|\,\mathcal N^{\varrho/2}_{j'}(c),
$
it remains to bound the second factor. By Minkowski's inequality in
$\ell^{\varrho/2}$, \eqref{eq:kernel decay} and $|J^*|\sim\mu^{-1}$, we have
\[
 \mathcal N^{\varrho/2}_{j'}(c)
 \le\int\Bigl(\sum_J\sup_{t\in J^*\cap I}|K_{j',t}(x-y)|^{\varrho/2}\Bigr)^{2/\varrho}|g(y)|\,dy \lesssim\mu\|g\|_1.
\]
Consequently,
\[\|\mathcal N^{\varrho/2}_{j'}(bc)\|_\infty\lesssim\lambda\mu\|f\|_1\|g\|_1.\]

\emph{The $L^2\times L^2\to L^{r_d}$ bound.}
By \eqref{eq:halfwave}, subadditivity of $\mathcal N^{\varrho/2}_{j'}$ and symmetry, it suffices to bound
$\mathcal N^{\varrho/2}_{j'}(Uf_\lambda\,Ug_\mu)$, where $f_\lambda=a_1(D)P_jf$
 and $g_\mu=a_2(D)P_{j'}g$, for
amplitudes $a_1=a^{(k)}_{\pm,\lambda,n}$, $a_2=a^{(k)}_{\pm,\mu,n'}$. Furthermore,
\[ \mathcal N^{\varrho/2}_{j'}(Uf_\lambda\,Ug_\mu)\le\sum_\nu\mathcal N^{\varrho/2}_{j'}(Uf_{\lambda,\nu}\,Ug_\mu).\]
By \ref{L1}, the function $H=Uf_{\lambda,\nu}(x,\cdot)\,Ug_\mu(x,\cdot)$ satisfies the
hypothesis of Lemma~\ref{lem:blockB} with
$s=\varrho/2$, $\tau=r_d\le\varrho/2$, $m=j'$ and $\mu$ in place of $\lambda$. Thus,
\[
 \mathcal N^{\varrho/2}_{j'}(Uf_\lambda\,Ug_\mu)\lesssim\mu^{1/r_d}\sum_\nu\|Uf_{\lambda,\nu}\,Ug_\mu\|_{L^{r_d}_t(\R)}.
\]

We take the $L^{r_d}_x$ norm and apply \ref{L2}. Including the factor
$(\lambda\mu)^{-(d-1)/2}$ from \eqref{eq:halfwave}, using
$s_c-\frac{d-1}2=-\alpha_d$ and the $L^2$ bounds for the amplitudes, and
summing over $n,n'$, we obtain
\[
 \|\mathcal N^{\varrho/2}_{j'}(bc)\|_{L^{r_d}}\lesssim(\lambda\mu)^{-\alpha_d}(\mu/\lambda)^{\gamma_d}\|f\|_2\|g\|_2.
\]

We complete the proof by bilinear complex interpolation between these two
bounds, with weight $\vartheta_d$ on the second, as in
\cite[Section~7.2]{LeeZhao}; this applies after linearizing the supremum
and the $\ell^{\varrho/2}$ sum in $\mathcal N^{\varrho/2}_{j'}$. Since $1-\frac{\vartheta_d}2=\frac1{p_4}$,
$\frac{\vartheta_d}{r_d}=\frac2{q_4}$ and $1-\vartheta_d=\vartheta_d\alpha_d$, the
result is the asserted bound.
\end{proof}

\subsection{Single pieces}
We verify hypothesis \hyp{S} of Proposition~\ref{prop:X}, using
\eqref{eq:mixedBORSS} and Lemma~\ref{lem:mixed}.

\begin{proposition}\label{prop:anchor3}
Let $d\ge3$ and $p_4<\varrho_0\le2$. Then hypothesis \hyp{S} of
Proposition~\ref{prop:X} holds with this $\varrho_0$ and $(p,q)=(p_4,q_4)$.
\end{proposition}

\begin{proof}
Let $\bar q=\frac{d+1}{d-1}\varrho_0'$. Complex interpolation between the first
and third bounds in \eqref{eq:mixedBORSS} with $\varrho=\varrho_0$ gives
\[
 \|\mathcal A_jf\|_{L^{q_4}(L^{\varrho_0})}\lesssim2^{-j/\varrho_0}\|f\|_{p_4}.
\]
Finally, Lemma~\ref{lem:mixed} with $s=\varrho_0$ and $c=1/\varrho_0$ gives \hyp{S}.
\end{proof}

\subsection{Conclusion}
We combine Propositions~\ref{prop:bil} and~\ref{prop:anchor3} with
Proposition~\ref{prop:X}.

\begin{proof}[Proof of Theorem~\ref{thm:Q4}\itm{b}]
Let $\varrho\ge2$. We apply Proposition~\ref{prop:X} with $(p,q)=(p_4,q_4)$ and $m=2$, which is
admissible since $p_4<2<q_4$, with any $\varrho_0\in(p_4,2)$, and with
$\varrho_1=\max\{2r_d,\varrho+1\}$. Hypothesis \hyp{S} is
Proposition~\ref{prop:anchor3}. Hypothesis \hyp{B} is
Proposition~\ref{prop:bil} with $\varrho_1$ in place of $\varrho$, a fixed
$\gamma_d\in(0,\frac1{d+1})$, and $\delta=\vartheta_d\gamma_d$.
\end{proof}

\section{The planar case}\label{sec:planar}
Throughout this section $d=2$, so that $(p_4,q_4)=(\frac52,5)$. The argument
follows Section~\ref{sec:dge3}, adapted to the different shape of the type
set in the plane (Section~\ref{sec:planar-intro}). We verify the hypotheses
of Proposition~\ref{prop:X} with $m=3$ in place of $m=2$. Hypothesis
\hyp{B} is obtained from the planar argument of Lee and Zhao
\cite[Section~5]{LeeZhao}, and hypothesis \hyp{S} from the local smoothing
estimate of \cite[Proposition~1.2]{Lee} in place of the mixed-norm
estimates \eqref{eq:mixedBORSS}.

\subsection{Facts from the planar argument of \texorpdfstring{\cite{LeeZhao}}{[LZ]}}
We use the following facts from \cite[Section~5]{LeeZhao}. Let $w$ be the
time weight there: a real Schwartz function with compactly supported Fourier
transform, $w(0)=0$ and $\inf_I|w|>0$. For $j\ge1$ and $\lambda=2^j$ let
\[
 W^\pm_\lambda h(x,t)=w(t)\lambda^{-1/2}U_\pm(t)P_jh(x),\qquad W_\lambda=W^+_\lambda.
\]
Since $w$ is real, $W^-_\lambda h=\overline{W_\lambda\bar h}$.
Dividing the amplitudes in \eqref{eq:halfwave} with $d=2$ by $w$, which is
possible since $w$ does not vanish on a neighborhood of $I$
\cite[Section~7.1]{LeeZhao}, we obtain, for $t\in I$ and $k\in\{0,1\}$,
\begin{equation}\label{eq:halfwaveW}
 \mathcal A^{(k)}_jf(\cdot,t)=\sum_{\pm}\sum_{n\in\mathbb Z}
 e^{2\pi int/T_0}W^\pm_\lambda\bigl(a^{(k)}_{\pm,\lambda,n}(D)f\bigr),
\end{equation}
where the new amplitudes, denoted again by $a^{(k)}_{\pm,\lambda,n}$, include
the multiplier of $\widetilde P_j$ (recall $P_j\widetilde P_j=P_j$), so that
$\|a^{(k)}_{\pm,\lambda,n}(D)\|_{L^p\to L^p}\lesssim_N(1+|n|)^{-N}$ for
$1\le p\le\infty$ and every $N$.

Let $\lambda=2^j$ and $\mu=2^{j'}$ with $\lambda\ge16\mu\ge32$, and let
$\varsigma=\mu/\lambda$. In
\cite[Section~5.1]{LeeZhao}, $W_\lambda h_1\,W_\mu h_2$ is decomposed into
pieces $\mathfrak b_\theta(h_1,h_2)$ at angular scales
$\mu^{-1/2}\lesssim\theta\lesssim1$ and a near-diagonal part
$\mathfrak n(h_1,h_2)$,
\begin{equation}\label{eq:LZdecomp}
 W_\lambda h_1\,W_\mu h_2=\sum_\theta\mathfrak b_\theta(h_1,h_2)+\mathfrak n(h_1,h_2),
\end{equation}
and for fixed $x$ the Fourier transforms in $t$ of all these terms are
supported in intervals of length $O(\lambda)$. We use the bounds of
\cite{LeeZhao} for these terms before Bernstein's inequality in $t$ is
applied. For $\frac{19}{10}<\mathfrak s<2$, small $\eps>0$, and
$(\frac1{p_1},\frac1{p_2},\frac1r)$ near $(\frac25,\frac25,\frac25)$ in the
range of \cite[Lemma~5.3]{LeeZhao}, the bound \cite[(5.15)]{LeeZhao} and the
summation over directions in the proof of \cite[Lemma~5.3]{LeeZhao} give
\begin{equation}\label{eq:F4}
 \|\mathfrak b_\theta(h_1,h_2)\|_{L^r_{x,t}}\lesssim\lambda^{-1/r}
 (\lambda\mu)^{\mathfrak e}\varsigma^{\gamma_\eps-\eps}\theta^{2-1/p_1-1/p_2-3/r}
 \|h_1\|_{p_1}\|h_2\|_{p_2},
\end{equation}
where $\mathfrak e=\frac1{2p_1}+\frac1{2p_2}-\frac1r$ and
$\gamma_\eps=\frac14-\frac1{2p_1}+\frac1{2p_2}+(\frac{5\mathfrak s}4-3-\mathfrak s\eps)\frac1r$.
For the near-diagonal part, \cite[Section~5.5]{LeeZhao}, the decoupling lemma
\cite[Lemma~5.2]{LeeZhao} and the summation over caps as in the proof of
\cite[Lemma~5.3]{LeeZhao} with $r=\frac52$ give
\begin{equation}\label{eq:F4n}
 \|\mathfrak n(h_1,h_2)\|_{L^{5/2}_{x,t}}\lesssim\lambda^{-2/5}\varsigma^{1/20-\eps}
 \|h_1\|_{5/2}\|h_2\|_{5/2}.
\end{equation}

\subsection{Single pieces}
We verify hypothesis \hyp{S} of Proposition~\ref{prop:X} for
$\varrho_0>\frac{14}3$, using the local smoothing estimate of
\cite[Proposition~1.2]{Lee}. For $1\le r<\infty$ consider the hypothesis
\begin{equation}\tag{W$_r$}\label{eq:Wr}
 \|\mathcal A_jf\|_{L^5(\R^2;L^r(\R))}\lesssim2^{-j/r}\|f\|_{L^{5/2}(\R^2)},\qquad j\ge1.
\end{equation}
By Lemma~\ref{lem:mixed} with $(p,q,s)=(\frac52,5,r)$ and $c=1/r$, \eqref{eq:Wr}
implies hypothesis \hyp{S} of Proposition~\ref{prop:X} with $\varrho_0=r$.

\begin{proposition}\label{prop:W}
Let $d=2$. Then \eqref{eq:Wr} holds for every $r>\frac{14}3$. More precisely, if
$\frac{14}3<q_1<5$, $q_1\le r$ and $\frac1{p_1}=1-\frac3{q_1}$, then
\begin{equation}\label{eq:q1bound}
 \|\mathcal A_jf\|_{L^{q_1}(L^r)}\lesssim2^{j(1-\frac5{q_1}-\frac1r)}\|f\|_{L^{p_1}}.
\end{equation}
\end{proposition}

\begin{proof}
Let $q_1$, $r$ and $p_1$ be as in the proposition. By
\cite[Proposition~1.2]{Lee}, if $\widehat h$ is supported in
$\{|\xi|\sim N\}$, then, with no $N^\varepsilon$ loss,
\begin{equation}\label{eq:LeeLS}
 \|U(t)h\|_{L^{q_1}(\R^2\times[1,2])}\lesssim N^{\frac32-\frac6{q_1}}\|h\|_{L^{p_1}}.
\end{equation}
Covering $[\frac12,4]$ by the dilates $[\frac12,1]$,
$[1,2]$, $[2,4]$ and rescaling, the same
holds on $\R^2\times[\frac12,4]$. The expansion \eqref{eq:halfwave}, derived in the same way with $I$
replaced by $[\frac12,4]$ and $\chi$ by $\chi_0$, gives
\[
 \|\mathcal A_jf\|_{L^{q_1}(\R^2\times\R)}\lesssim2^{-j/2}2^{j(\frac32-\frac6{q_1})}\|f\|_{p_1}
 =2^{j(1-\frac6{q_1})}\|f\|_{p_1}.
\]
To pass from $L^{q_1}_t$ to $L^r_t$, write $\mathcal A_jf=\sum_l\Lambda_l\mathcal A_jf$.
For $|l-j|\le10$, Bernstein's inequality in $t$ gives
\[
 \|\Lambda_l\mathcal A_jf(x,\cdot)\|_{L^r}\lesssim2^{j(1/q_1-1/r)}\|\mathcal A_jf(x,\cdot)\|_{L^{q_1}},
\]
and $2^{j(1-6/q_1)}2^{j(1/q_1-1/r)}=2^{j(1-5/q_1-1/r)}$. For $|l-j|>10$ we take the
$L^r_t$ norm of the kernel bound from the proof of
Lemma~\ref{lem:mixed} and apply Minkowski's and Young's inequalities in $x$,
the latter since $p_1\le q_1$; these terms are $O(2^{-jN})\|f\|_{p_1}$.
This proves \eqref{eq:q1bound}.

Given $r>\frac{14}3$, choose $q_1\in(\frac{14}3,5)$ with $q_1\le r$. By
Lemma~\ref{lem:kernel}, Minkowski's inequality and H\"older's inequality in
$t$, $\|\mathcal A_jf\|_{L^\infty(L^r)}\lesssim2^{j(1-1/r)}\|f\|_1$.
The points $(1,0)$ and $(\frac1{p_1},\frac1{q_1})$ lie on the line
$\frac1p+\frac3q=1$, which passes through $Q_4$, and $\frac1{q_1}>\frac15$, so
$Q_4$ lies between them. Complex interpolation of $L^\infty(L^r)$ and
$L^{q_1}(L^r)$ therefore gives \eqref{eq:Wr}.
\end{proof}

\subsection{The bilinear estimate}\label{subsect:bilinear}
We verify hypothesis \hyp{B} of Proposition~\ref{prop:X}, following the
planar argument of \cite[Section~5]{LeeZhao}.

\begin{proposition}\label{prop:bil2}
Let $d=2$, $\varrho>5$, $k\in\{0,1\}$, $j\ge j'\ge1$, $\lambda=2^j$, $\mu=2^{j'}$
and $\varsigma=\mu/\lambda$. There is $c_0>0$, independent of $\varrho$, such that
\[
 \|\mathcal N^{\varrho/2}_{j'}(\mathcal A^{(k)}_jf\,\mathcal A^{(k)}_{j'}g)\|_{L^{5/2}}\lesssim
 \varsigma^{c_0}\|f\|_{5/2}\|g\|_{5/2}.
\]
\end{proposition}

\begin{proof}
\emph{Comparable frequencies, $\lambda<16\mu$.} Choose $r\in(\frac{14}3,5)$. By
\eqref{eq:CS}, $\mathcal N^\varrho\le\mathcal N^r$, H\"older's inequality, and \hyp{S} with
$\varrho_0=r$ (Proposition~\ref{prop:W}),
\[
 \|\mathcal N^{\varrho/2}_{j'}(bc)\|_{5/2}\lesssim\|\mathcal N^r_j(b)\|_5\|\mathcal N^r_{j'}(c)\|_5
 \lesssim\|f\|_{5/2}\|g\|_{5/2},
\]
where $b=\mathcal A^{(k)}_jf$ and $c=\mathcal A^{(k)}_{j'}g$. This gives the proposition in this case, since $\varsigma\ge1/16$.

\emph{Reduction for $\lambda\ge16\mu$.} Insert \eqref{eq:halfwaveW} for $b$ and $c$. Since
$\mathcal N^{\varrho/2}_{j'}$ is subadditive, we have
\[
 \mathcal N^{\varrho/2}_{j'}(bc)\le\sum_{\pm,\pm',n,n'}
 \mathcal G^{\varrho/2}_{j'}\bigl(W_\lambda h_1\,W_\mu h_2\bigr),
\]
with $\mathcal G$ as in Lemma~\ref{lem:blockB}, $h_1=a^{(k)}_{\pm,\lambda,n}(D)f$ or its conjugate and
$h_2=a^{(k)}_{\pm',\mu,n'}(D)g$ or its conjugate. By the decay of the amplitudes, it suffices to show
\[
 \|\mathcal G^{\varrho/2}_{j'}(W_\lambda h_1\,W_\mu h_2)\|_{5/2}\lesssim\varsigma^{c_0}\|h_1\|_{5/2}\|h_2\|_{5/2}.
\]
Set
\[ \mathfrak t^\varrho_\theta(h_1,h_2)(x)=\mathcal G^{\varrho/2}_{j'}\bigl(\mathfrak b_\theta(h_1,h_2)(x,\cdot)\bigr). \]
 By \eqref{eq:LZdecomp} and the subadditivity of $\mathcal G^{\varrho/2}_{j'}$, we obtain
\[
 \mathcal G^{\varrho/2}_{j'}(W_\lambda h_1W_\mu h_2)\le\sum_\theta\mathfrak t^\varrho_\theta(h_1,h_2)+\mathcal G^{\varrho/2}_{j'}(\mathfrak n(h_1,h_2)).
\]
It remains to bound these two terms.

\emph{Angular pieces.}
Fix $\frac{19}{10}<\mathfrak s<2$, let $c_1=\frac12(\frac{\mathfrak s}2-\frac{19}{20})$, the constant of \cite[Proposition~5.1]{LeeZhao}, and choose $0<\eps<\min\{\frac1{40},\frac{c_1}{1+2\mathfrak s/5}\}$. At $(\frac25,\frac25,\frac25)$ we have $\gamma_\eps-\eps=2c_1-(1+\frac{2\mathfrak s}5)\eps>c_1$. Fix a neighborhood of $(\frac25,\frac25,\frac25)$ on which \eqref{eq:F4} holds, $\gamma_\eps-\eps\ge c_1$ and $r<\varrho/2$, and let $(\frac1{p_1},\frac1{p_2},\frac1r)$ lie in it. Then Lemma~\ref{lem:blockB} for $\mathcal G^{\varrho/2}_{j'}$ with $\tau=r$
and $m=j'$, together with the Fourier support
property above, gives
\[
 \|\mathfrak t^\varrho_\theta(h_1,h_2)\|_{L^r_x}\lesssim\lambda^{1/r}\|\mathfrak b_\theta(h_1,h_2)\|_{L^r_{x,t}}.
\]
Then \eqref{eq:F4} yields
\[
 \|\mathfrak t^\varrho_\theta(h_1,h_2)\|_{L^r}\lesssim(\lambda\mu)^{\mathfrak e}
 \varsigma^{\gamma_\eps-\eps}\theta^{2-1/p_1-1/p_2-3/r}\|h_1\|_{p_1}\|h_2\|_{p_2}.
\]
This is the bound of \cite[Lemma~5.3]{LeeZhao} for $\mathfrak t^\varrho_\theta$. The operator
$\sum_\theta\mathfrak t^\varrho_\theta$ is bisublinear, so Bourgain's summation argument and the
multilinear real interpolation of \cite[Section~5.4]{LeeZhao} give
\[
 \Bigl\|\sum_\theta\mathfrak t^\varrho_\theta(h_1,h_2)\Bigr\|_{5/2}\lesssim\varsigma^{c_1}\|h_1\|_{5/2}\|h_2\|_{5/2}.
\]

\emph{Near-diagonal part.} By Lemma~\ref{lem:blockB} with $\tau=5/2\le\varrho/2$
and $m=j'$, and by \eqref{eq:F4n},
\[
 \|\mathcal G^{\varrho/2}_{j'}(\mathfrak n(h_1,h_2))\|_{5/2}\lesssim\lambda^{2/5}
 \|\mathfrak n(h_1,h_2)\|_{L^{5/2}_{x,t}}\lesssim\varsigma^{1/20-\eps}\|h_1\|_{5/2}\|h_2\|_{5/2}.
\]
Since $\eps<\frac1{40}$ and $c_1<\frac1{40}$, we have $\frac1{20}-\eps>c_1$, and the
proposition holds with $c_0=c_1$.
\end{proof}

\subsection{Proof of Theorem~\ref{thm:planar}}
\emph{Part \itm{a}.} Let $\varrho>\frac{14}3$, and choose $r\in(\frac{14}3,\varrho)$ and
$\varrho_1>\max\{5,\varrho\}$. By Proposition~\ref{prop:W} and Lemma~\ref{lem:mixed},
hypothesis \hyp{S} holds with $\varrho_0=r$, and hypothesis \hyp{B} is
Proposition~\ref{prop:bil2} with $\varrho_1$ in place of $\varrho$.
Proposition~\ref{prop:X} with $(p,q)=(\frac52,5)$ and $m=3$ gives part \itm{a}.

\emph{Part \itm{b}.} Let $\varrho>\frac{14}3$, choose $q_1$ with
$\frac{14}3<q_1<\min\{5,\varrho\}$, and let $\frac1{p_1}=1-\frac3{q_1}$. For $j\ge1$, by \eqref{eq:q1bound} with $r=\varrho$ and
the passage from $L^\varrho_t$ to $\mathbf B_\varrho$ used for Lemma~\ref{lem:var:pieces},
\[
 \|\mathcal A_jf\|_{L^{q_1}(\mathbf B_\varrho)}\lesssim2^{-j(\frac5{q_1}-1)}\|f\|_{L^{p_1}}.
\]
For $j=0$, the kernel of $\mathcal A_0$ and its $t$-derivative are bounded by $C_N(1+|y|)^{-N}$, and Young's inequality gives the same bound. Applied to
$\widetilde P_jf$, this is hypothesis \hyp{I} of
Lemma~\ref{lem:block} with $X=\mathbf B_\varrho$, $T_jf(x)=\mathcal A_jf(x,\cdot)$ (strongly measurable as in Section~\ref{sec:proofQ3Q4}), $a=p_1$, $\tilde q=q_1$ and
$\delta_0=\frac5{q_1}-1>0$. By Lemma~\ref{lem:cubeB}, hypothesis \hyp{L} holds in its $L^\infty$ form \eqref{eq:Linfty} with
$\varepsilon_0=1/\varrho'$. Here
$\theta=1/(1+\delta_0)=q_1/5$ and $a'=q_1/3$, so \eqref{eq:blockexp}
gives $\frac1q=\frac\theta{q_1}=\frac15$ and
$\frac1p=1-\frac\theta{a'}=1-\frac35=\frac25$. Hence
Lemma~\ref{lem:block} and \eqref{eq:var:embed} give
\[
 \|\Vrho Af\|_{L^{5,5/2}}+\|M_{\loc}f\|_{L^{5,5/2}}
 \lesssim\bigl\|\,\|\mathcal Af\|_{\mathbf B_\varrho}\bigr\|_{L^{5,5/2}}
 \lesssim\|f\|_{L^{5/2,1}}.
\]
This is part \itm{b}. \qed

\begin{remark}[A conditional statement]\label{rem:conditional}
The proof of part \itm{a} uses \eqref{eq:Wr} only through hypothesis \hyp{S}. It
therefore shows that, for $d=2$, $\varrho\ge3$ and $1\le r<\varrho$, the
hypothesis \eqref{eq:Wr} implies that $\Vrho A$ is bounded from $L^{5/2}$ to
$L^5$. By Proposition~\ref{prop:W}, \eqref{eq:Wr} holds for $r>\frac{14}3$. If
the estimate \eqref{eq:LeeLS} of \cite[Proposition~1.2]{Lee} held for all
$q>q_*$ on the line $\frac1p+\frac3q=1$, for some $4\le q_*<\frac{14}3$, then
the proof of Proposition~\ref{prop:W} would give \eqref{eq:Wr} for $r>q_*$,
and hence strong type for $\varrho>q_*$.
\end{remark}

\section{Sharpness}\label{sec:sharp}
We prove Propositions~\ref{cor:variation} and~\ref{prop:Q4sharp}.

\subsection{The vertex \texorpdfstring{$Q_3$}{Q3}}
Throughout this subsection $d\ge3$. The failure for $r>1$ follows from Lemma~\ref{lem:singular}, and the passage from $M_{\loc}$ to
$\Vrho A$ uses only Lemma~\ref{lem:A1}. The main step is a counterexample for $M_{\loc}$ with $r=1$
and $s<p_c$, built from thin plates.

\begin{lemma}\label{lem:plate}
Let $0<\delta\le\rho\le\delta^{1/2}\le1$, and let
\begin{gather*}
 \Pi=\{(y',y_d):|y'|<\rho,\ |y_d|<\delta\},\\
 \Omega=\{(x',x_d):|x'|<\tfrac{\delta}{10\rho},\ \tfrac54<x_d<\tfrac74\}.
\end{gather*}
Then $M_{\loc}\ind_\Pi\ge c_d\rho^{d-1}$ on $\Omega$, where $c_d>0$ depends only on $d$.
\end{lemma}

\begin{proof}
Let $x\in\Omega$ and $\nu=x/|x|$. Since $|x'|<1/10$, we have
$5/4<|x|<2$ and $|\nu-e_d|\le|x'|$. Let $\omega\in\sphere$ with
$\vartheta=\angle(\omega,\nu)<\rho/4$, and write
$\omega=\cos\vartheta\,\nu+\sin\vartheta\,\zeta$ with $\zeta\perp\nu$ and
$|\zeta|=1$. Then
\[
 y=x-|x|\omega=|x|\bigl((1-\cos\vartheta)\,\nu-\sin\vartheta\,\zeta\bigr),
\]
so $|y|=2|x|\sin(\vartheta/2)\le|x|\vartheta<\rho/2$ and
$y_d=|x|(1-\cos\vartheta)\nu_d-|x|\sin\vartheta\,\zeta_d$. Since $\zeta\perp\nu$,
we have $|\zeta_d|=|\zeta\cdot(e_d-\nu)|\le|\nu-e_d|\le|x'|<\delta/(10\rho)$.
Using $|\nu_d|\le1$, $|x|<2$, $\vartheta<\rho/4$ and
$\rho^2\le\delta$, we obtain
\[
 |y_d|\le\tfrac12|x|\vartheta^2+|x|\vartheta\,\frac{\delta}{10\rho}
 <\frac{\rho^2}{16}+\frac\delta{20}<\delta.
\]
Thus $y\in\Pi$, and
$M_{\loc}\ind_\Pi(x)\ge A_{|x|}\ind_\Pi(x)\ge\sigma(\{\omega:\angle(\omega,\nu)<\rho/4\})\gtrsim\rho^{d-1}$.
\end{proof}

\begin{proof}[Proof of Proposition~\ref{cor:variation}]
\emph{Step 1: $M_{\loc}$ with $r=1$ and $1\le s<p_c$.} Let $N\ge2$ and
$\varepsilon=2^{-d(d+1)N}$, and for $0\le k<N$ put
\[ \rho_k=\varepsilon^{1/(d+1)}2^{-k}, \quad \delta_k=\varepsilon\rho_k^{1-d}.\]
Since $\varepsilon^{1/d}<\rho_k\le\varepsilon^{1/(d+1)}$, we have
$\delta_k\le\rho_k\le\delta_k^{1/2}\le1$. Let $\Pi_k$ and $\Omega_k$ be the
sets of Lemma~\ref{lem:plate} for $(\rho,\delta)=(\rho_k,\delta_k)$, and put
$\Pi^{(N)}=\bigcup_{k=0}^{N-1}(\Pi_k+10ke_1)$. The translated plates are
pairwise disjoint, each of measure $\sim\varepsilon$, so
\begin{equation}\label{eq:plateinput}
 \|\ind_{\Pi^{(N)}}\|_{L^{p_c,1}}\sim(N\varepsilon)^{1/p_c}.
\end{equation}

Let $g=M_{\loc}\ind_{\Pi^{(N)}}$ and $\lambda_k=c_d\rho_k^{d-1}$. Then
$g\ge\lambda_k$ on $\Omega_k+10ke_1$, and $W_k=|\Omega_k|=c_d'(\delta_k/\rho_k)^{d-1}$
satisfies $W_k=2^{d(d-1)}W_{k-1}$ and $\lambda_kW_k^{1/d}=c_d''\varepsilon^{1/p_c}$.
Since $g^*(u)\ge\lambda_k$ for $u<W_k$, we have
$u^{1/d}g^*(u)\ge W_{k-1}^{1/d}\lambda_k\gtrsim\varepsilon^{1/p_c}$ for
$W_{k-1}<u<W_k$, $1\le k<N$. Each of these $N-1$ intervals has measure
$d(d-1)\log2$ with respect to $du/u$, so
$\|g\|_{L^{d,s}}^s\gtrsim_s(N-1)\varepsilon^{s/p_c}$, and by
\eqref{eq:plateinput}
\[
 \frac{\|g\|_{L^{d,s}}}{\|\ind_{\Pi^{(N)}}\|_{L^{p_c,1}}}
 \gtrsim_s(N-1)^{1/s}N^{-1/p_c}\longrightarrow\infty,
\]
since $s<p_c$. To obtain smooth inputs, let $F_N\in C_c^\infty$ satisfy $0\le F_N\le1$ and $F_N=1$ on $\Pi^{(N)}$, with support in the union of the
doubled plates $2\Pi_k+10ke_1$, which are still pairwise disjoint. Then
$\|F_N\|_{L^{p_c,1}}\sim(N\varepsilon)^{1/p_c}$ and $M_{\loc}F_N\ge g$,
so the estimate fails for $f\in C_c^\infty$ if $r=1$ and $1\le s<p_c$.

\emph{Step 2: $\Vrho A$.} Suppose that
$\|\Vrho Af\|_{L^{d,s}}\lesssim\|f\|_{L^{p_c,r}}$ for $f\in C_c^\infty$. By
Lemma~\ref{lem:A1} at $Q_3$, $M_{\loc}$ is then bounded on $C_c^\infty$ from
$L^{p_c,r}$ to $L^{d,\max\{r,s\}}$. If $r=1$ and $s<p_c$, this space is
$L^{d,s}$, which contradicts Step~1. If $r>1$, it is contained in
$L^{d,\infty}$, which contradicts Lemma~\ref{lem:singular}.
\end{proof}

\subsection{The vertex \texorpdfstring{$Q_4$}{Q4}}\label{sec:caps}
In this subsection $d\ge2$, and $T$ is $M_{\loc}$ or $\Vrho A$ with any
$\varrho\ge1$. We prove Proposition~\ref{prop:Q4sharp}, using curved caps of
equal volume.

Let $v_{d-1}=|B^{d-1}(0,1)|$ and $t_*=\frac32$, and let
\[\phi(y')=t_*-\sqrt{t_*^2-|y'|^2}\] for $|y'|\le t_*$, so that $\{(y',\phi(y'))\}$
describes the sphere of radius $t_*$ centered at $t_*e_d$ near the origin.
For sufficiently small fixed $\rho_*,c_0>0$ and $0<\rho\le2\rho_*$,
$0<\delta\le c_0\rho^2$, let
\begin{equation}\label{eq:capsets}
\begin{aligned}
 E_{\rho,\delta}&=\{y:|y'|<\rho,\ |y_d-\phi(y')|<\delta\},\\
 \Omega_{\rho,\delta}&=\{x:|x'|<c_1\delta/\rho,\ |x_d-t_*|<c_1\delta/\rho^2\},
\end{aligned}
\end{equation}
where $c_1>0$ is a sufficiently small constant depending on $d$. Then
\begin{equation}\label{eq:capvol}
 |E_{\rho,\delta}|=2v_{d-1}\delta\rho^{d-1},\qquad
 |\Omega_{\rho,\delta}|=2v_{d-1}c_1^d\delta^d\rho^{-(d+1)}.
\end{equation}

\begin{lemma}\label{lem:cap}
For $x\in\Omega_{\rho,\delta}$ we have $1<|x|<2$ and
$A_{|x|}\ind_{E_{\rho,\delta}}(x)\ge c_d\rho^{d-1}$, where $c_d>0$ depends only on $d$.
\end{lemma}
\begin{proof}
Let $x\in\Omega_{\rho,\delta}$. Since $|x-t_*e_d|\le2c_0c_1$,
$1<|x|<2$. Near the origin the sphere $\{y:|x-y|=|x|\}$ is the graph
$y_d=\Gamma_x(y')=x_d-\sqrt{x_d^2+2x'\cdot y'-|y'|^2}$, and
$\Gamma_{t_*e_d}=\phi$. For $1\le k\le d-1$,
\[\partial_{x'_k}\Gamma_x(y')=-y'_k(x_d^2+2x'\cdot y'-|y'|^2)^{-1/2},\]
and at $x'=0$,
\[
 \partial_{x_d}\Gamma_{(0,x_d)}(y')=-\frac{|y'|^2}{\sqrt{x_d^2-|y'|^2}\,
 \bigl(x_d+\sqrt{x_d^2-|y'|^2}\bigr)}.
\]
The radicands are bounded below, so these derivatives are $O(|y'|)$ and
$O(|y'|^2)$. Applying the mean value theorem first in $x'$ and then in
$x_d$ at $x'=0$, we obtain, for $|y'|<\rho/2$,
\[
 |\Gamma_x(y')-\phi(y')|\lesssim|x'||y'|+|x_d-t_*||y'|^2\lesssim c_1\delta.
\]
Hence, if $c_1$ is small enough, the part of the sphere over
$\{|y'|<\rho/2\}$ lies in $E_{\rho,\delta}$; since $|x|\sim1$, its
normalized surface measure is $\gtrsim\rho^{d-1}$.
\end{proof}

The key point is that every such cap is extremal. Indeed, let $\lambda=c_d\rho^{d-1}$ be the lower bound of
Lemma~\ref{lem:cap} and $W=|\Omega_{\rho,\delta}|$. Since $d/q_4=1/p_4$ and
$(d+1)/q_4+(d-1)/p_4=d-1$, \eqref{eq:capvol} gives
\begin{equation}\label{eq:capextremal}
 \lambda W^{1/q_4}\sim\rho^{(d-1)-\frac{d+1}{q_4}}\delta^{\frac d{q_4}}
 =\rho^{\frac{d-1}{p_4}}\delta^{\frac1{p_4}}\sim|E_{\rho,\delta}|^{1/p_4}
\end{equation}
for every admissible pair $(\rho,\delta)$. As $M_{\loc}\ind_{E_{\rho,\delta}}\ge\lambda$
on $\Omega_{\rho,\delta}$, each cap attains, up to a constant, the restricted
weak-type bound of $M_{\loc}$ at $Q_4$ \cite[Theorem~1.4]{Lee}.

\begin{proof}[Proof of Proposition~\ref{prop:Q4sharp}]
By Lemma~\ref{lem:A1} at $Q_4$, it suffices to consider $T=M_{\loc}$.
For $N\ge2$ and $1\le i\le N$, let
\[
 \rho_i=\rho_*2^{-i},\qquad w_N=c_0\rho_N^{d+1},\qquad
 \delta_i=w_N\rho_i^{1-d},
\]
so that $\delta_i\le c_0\rho_i^2$ and $|E_{\rho_i,\delta_i}|\sim w_N$.
Choose $\chi_i\in C_c^\infty$ with $0\le\chi_i\le1$, $\chi_i=1$ on
$E_{\rho_i,\delta_i}$ and $\supp\chi_i\subset E_{2\rho_i,2\delta_i}$. Set
\[
 f_N=1-\prod_{i=1}^N(1-\chi_i).
\]
Then $f_N\in C_c^\infty$, $0\le f_N\le1$,
$f_N=1$ on each $E_{\rho_i,\delta_i}$, and $|\supp f_N|\lesssim Nw_N$, so
$\|f_N\|_{L^{p_4,1}}\lesssim(Nw_N)^{1/p_4}$ by \eqref{eq:indicator}.

Let $\Omega_i=\Omega_{\rho_i,\delta_i}$, $W_i=|\Omega_i|$ and
$\lambda_i=c_d\rho_i^{d-1}$. By \eqref{eq:capvol} and \eqref{eq:capextremal}, we have
\[W_i\sim w_N^d\rho_i^{-(d^2+1)},\qquad W_{i+1}=2^{d^2+1}W_i,\qquad\lambda_iW_i^{1/q_4}\sim w_N^{1/p_4}.\]
Since $f_N\ge\chi_i$ for every $1\le i\le N$, positivity and
Lemma~\ref{lem:cap} give $M_{\loc}f_N(x)\ge A_{|x|}f_N(x)\ge\lambda_i$ for
$x\in\Omega_i$, so $(M_{\loc}f_N)^*(u)\ge\lambda_i$ for $u<W_i$. The
intervals $(W_i/2,W_i)$ are pairwise disjoint, since $W_{i+1}=2^{d^2+1}W_i$.
Hence,
\[
 \|M_{\loc}f_N\|_{L^{q_4,s}}^s\ge\sum_{i=1}^N\lambda_i^s\int_{W_i/2}^{W_i}
 u^{s/q_4}\frac{du}u\gtrsim_sNw_N^{s/p_4}
\]
for $s<\infty$. Finally, if $s<p_4$, then
\[
 \frac{\|M_{\loc}f_N\|_{L^{q_4,s}}}{\|f_N\|_{L^{p_4,1}}}\gtrsim_sN^{1/s-1/p_4}
 \longrightarrow\infty. \qedhere
\]
\end{proof}

\subsection{The input index at \texorpdfstring{$Q_4$}{Q4}}
Proposition~\ref{prop:Q4sharp} concerns the input space $L^{p_4,1}$. For the
other input spaces $L^{p_4,r}$, the caps give the following restriction on the
target space.

\begin{proposition}\label{prop:rles}
Let $d\ge2$, $1\le r,s\le\infty$, and let $T$ be $M_{\loc}$ or $\Vrho A$ with
$\varrho\ge1$. If $\|Tf\|_{L^{q_4,s}}\lesssim\|f\|_{L^{p_4,r}}$ for
$f\in C_c^\infty(\R^d)$, then $s\ge\max\{p_4,r\}$.
\end{proposition}

\begin{proof}
The condition $s\ge p_4$ follows from Proposition~\ref{prop:Q4sharp}, since
$L^{p_4,1}\subset L^{p_4,r}$. For
$s\ge r$ we argue directly for both choices of $T$, since
Lemma~\ref{lem:A1} gives only $M_{\loc}:L^{p_4,r}\to L^{q_4,r}$ for $r>s$.

By \eqref{eq:capextremal}, every cap with $\delta\le c_0\rho^2$ is
extremal; thus we may fix $\rho=\rho_*$ and vary $\delta$. Let
$\delta_i=c_0\rho_*^22^{-i}$ and $E_i=E_{\rho_*,\delta_i}$ for
$1\le i\le N$. Choose $\chi_i\in C_c^\infty$ with $0\le\chi_i\le1$,
$\chi_i=1$ on $E_i$ and $\supp \chi_i\subset E_{2\rho_*, 2\delta_i}$,
so that $|\supp\chi_i|\lesssim|E_i|$. Choose points $z_i$ with
$|z_i-z_k|\ge10$ for $i\ne k$, and put
\[
 f=\sum_{i=1}^Na_i\chi_i(\cdot-z_i),\quad a_i=|E_i|^{-1/p_4}.
\]
Since the $a_i$ increase and the $|E_i|$ decrease geometrically,
$|\{f>\mu\}|\lesssim|E_i|$ for $a_{i-1}\le\mu<a_i$, where $a_0=0$. Hence, by
\eqref{eq:layercake} we have
\[
 \|f\|_{L^{p_4,r}}^r\lesssim\sum_{i=1}^N\int_{a_{i-1}}^{a_i}\mu^{r-1}|E_i|^{r/p_4}\,d\mu
 \le\sum_{i=1}^Na_i^r|E_i|^{r/p_4}=N
\]
for $r<\infty$ and similarly $\|f\|_{L^{p_4,\infty}}\lesssim1$.

Let $\Omega_i=z_i+\Omega_{\rho_*,\delta_i}$, $W_i=|\Omega_i|\sim\delta_i^d$
and $\lambda=c_d\rho_*^{d-1}$. For $x\in\Omega_i$, the sphere of radius $1$
about $x$ misses $\supp f$, since $x-z_i$ is close to $t_*e_d$; hence
$A_1f(x)=0$. By Lemma~\ref{lem:cap} applied to $x-z_i$,
$A_tf(x)\ge a_i\lambda$ with $t=|x-z_i|\in(1,2)$, so $Tf(x)\ge a_i\lambda$
for both choices of $T$; for $\Vrho A$ we use the single increment between
the radii $1$ and $t$. Since $a_i\lambda W_i^{1/q_4}\sim1$ by
\eqref{eq:capextremal} and $W_{i+1}=2^{-d}W_i\le W_i/2$, the argument in
the proof of Proposition~\ref{prop:Q4sharp} gives
$\|Tf\|_{L^{q_4,s}}\gtrsim N^{1/s}$ for $s<\infty$. The ratio of the norms
is $\gtrsim N^{1/s-1/r}$, which is unbounded if $r>s$.
\end{proof}

\section{The maximal function and the critical segment}\label{sec:maximal}
Throughout this section $d\ge3$. We prove Proposition~\ref{prop:segment},
first for $M_{\loc}$, using the restricted weak-type estimate at $Q_3$
(Proposition~\ref{prop:lee}), and then for $\Vrho A$.

\begin{proposition}[{\!\!\cite[Theorem~4.3]{HamKahLeeLi}}]\label{prop:lee}
If $d\ge3$, then $M_{\loc}$ is bounded from $L^{p_c,1}(\R^d)$ to
$L^{d,\infty}(\R^d)$.
\end{proposition}
This is the restricted weak-type estimate at $Q_3$. It goes back to
\cite[Theorem~1.4]{Lee},
which states the estimates $L^{p,1}\to L^{q,\infty}$ at the vertices $Q_2$, $Q_3$,
$Q_4$ and strong type on the rest of the boundary of $Q_1Q_2Q_3Q_4$;
\cite[Theorem~4.3]{HamKahLeeLi} corrects these assertions to restricted weak
type on $[Q_2,Q_3]\cup\{Q_4\}$.

\begin{proposition}\label{prop:localpositive}
If $d\ge3$, then
\begin{equation}\label{eq:localpositive}
 \|M_{\loc}f\|_{L^{p_c}(\R^d)}
 \lesssim\|f\|_{L^{p_c,1}(\R^d)}.
\end{equation}
\end{proposition}

\begin{proof}
We localize Proposition~\ref{prop:lee} to unit cubes. Let $Q$ range over the unit cubes $k+[0,1)^d$, $k\in\mathbb Z^d$,
and let $Q^*=\{y\in \mathbb{R}^d:\operatorname{dist}(y,Q)\le2\}$. If $x\in Q$ and
$1\le t\le2$, then $x-t\omega\in Q^*$ for all $\omega\in\sphere$. Thus, for every measurable set $E$ of finite measure,
\begin{equation}\label{eq:localization}
 M_{\loc}\ind_E(x)=M_{\loc}\ind_{E\cap Q^*}(x),\quad x\in Q.
\end{equation}
If $h\in L^{d,\infty}$, then
$|Q\cap\{|h|>\lambda\}|\le\min\{1,(\|h\|_{L^{d,\infty}}/\lambda)^d\}$ for
$\lambda>0$. Since $p_c<d$, \eqref{eq:layercake} with $p=r=p_c$ gives
\[
 \|h\|_{L^{p_c}(Q)}^{p_c}\lesssim\int_0^\infty\lambda^{p_c-1}
 \min\bigl\{1,(\|h\|_{L^{d,\infty}}/\lambda)^d\bigr\}\,d\lambda
 \sim\|h\|_{L^{d,\infty}}^{p_c}.
\]
By \eqref{eq:localization}, Proposition~\ref{prop:lee}, and
\eqref{eq:indicator},
\[
 \|M_{\loc}\ind_E\|_{L^{p_c}(Q)}^{p_c}
 \lesssim\|M_{\loc}\ind_{E\cap Q^*}\|_{L^{d,\infty}}^{p_c}
 \lesssim|E\cap Q^*|.
\]
The sets $Q^*$ have bounded overlap, so summing over $Q$ gives
$\|M_{\loc}\ind_E\|_{p_c}\lesssim|E|^{1/p_c}$. Decomposing $f$ into level sets as in Step~1 of the proof of
Lemma~\ref{lem:block}, we obtain \eqref{eq:localpositive} from this estimate.
\end{proof}

\begin{proof}[Proof of Proposition~\ref{prop:segment}\itm{a} for $M_{\loc}$]
Sufficiency follows from Proposition~\ref{prop:localpositive}, since
$L^{p_c}\subset L^{p_c,s}$ for $s\ge p_c$. If $M_{\loc}$ is bounded from
$L^{p_c,r}$ to $L^{p_c,s}$, then $r=1$ by Lemma~\ref{lem:singular}. It
remains to show that $s\ge p_c$ is necessary.

Let $s<p_c$ and $N\ge2$. For $1\le j\le N$, set $r_j=j^{-1/d}/100$ and
\[
 U_N=\bigcup_{j=1}^NB(10je_1,r_j),\qquad
 \mathcal R_j=\{x:5/4<|x-10je_1|<7/4\}.
\]
The balls are pairwise disjoint, and so are the annuli; the annuli have a
common measure $V\sim1$. By
\eqref{eq:indicator},
\[
 \|\ind_{U_N}\|_{L^{p_c,1}}
 \sim(\log N)^{1/p_c}.
\]
For $x\in\mathcal R_j$, let $t(x)=|x-10je_1|\in(1,2)$. With
$\nu=(x-10je_1)/t(x)$, we have $x-t(x)\omega\in B(10je_1,r_j)$ whenever
$\angle(\omega,\nu)<r_j/t(x)$. Hence,
\[
 M_{\loc}\ind_{U_N}(x)\ge A_{t(x)}\ind_{B(10je_1,r_j)}(x)
 \ge c_dr_j^{d-1}\sim j^{-1/p_c}
\]
for $x\in\mathcal R_j$.
Thus, for $1\le k\le N$, $M_{\loc}\ind_{U_N}\gtrsim k^{-1/p_c}$ on
$\mathcal R_1\cup\dots\cup\mathcal R_k$, whose measure is $kV$. Consequently, we have
\[
 (M_{\loc}\ind_{U_N})^*(u)\gtrsim u^{-1/p_c},\qquad V\le u<NV.
\]
By \eqref{eq:lorentz}, $\|M_{\loc}\ind_{U_N}\|_{L^{p_c,s}}^s\gtrsim_s\int_V^{NV}du/u=\log N$.
Hence the ratio
\[
 \|M_{\loc}\ind_{U_N}\|_{L^{p_c,s}}/\|\ind_{U_N}\|_{L^{p_c,1}}\gtrsim(\log N)^{1/s-1/p_c}
\]
is unbounded as $N\to\infty$.
\end{proof}

\begin{proof}[Proof of Proposition~\ref{prop:segment}\itm{b} for $M_{\loc}$]
Let
$p_c<q<d$. The necessity of $r=1$ follows from
Lemma~\ref{lem:singular}.
Conversely, let
$\|f\|_{L^{p_c,1}}=1$ and $g=M_{\loc}f$. Propositions~\ref{prop:lee} and~\ref{prop:localpositive} give
\[
 g^*(u)\lesssim\min\bigl\{u^{-1/p_c},u^{-1/d}\bigr\}
 =\begin{cases}u^{-1/d},&0<u\le1,\\ u^{-1/p_c},&u>1.\end{cases}
\]
Since $p_c<q<d$, inserting this bound into
\eqref{eq:lorentz} gives, for $1\le s<\infty$,
\[
 \|g\|_{L^{q,s}}^s\lesssim\int_0^1u^{s(1/q-1/d)}\,\frac{du}{u}
 +\int_1^\infty u^{s(1/q-1/p_c)}\,\frac{du}{u}<\infty,
\]
and similarly $\|g\|_{L^{q,\infty}}\lesssim1$. Hence $M_{\loc}$ is
bounded from $L^{p_c,1}$ to $L^{q,s}$ for every $1\le s\le\infty$.
\end{proof}

\begin{proof}[Proof of Proposition~\ref{prop:segment} for $\Vrho A$]
Let $\varrho>p_c$ and $T=\Vrho A$.

\emph{Sufficiency.} By \cite[Theorems~1.2(iii) and~1.4(iii)]{BORSS}, $T$ is
bounded from $L^{p_c,1}$ to $L^{p_c}$, and $L^{p_c}\subset L^{p_c,s}$ for
$s\ge p_c$; this gives the sufficiency in \itm{a}. For \itm{b}, let
$\|f\|_{L^{p_c,1}}=1$ and $g=Tf$. The bound $L^{p_c,1}\to L^{p_c}$ and
Theorem~\ref{thm:variation}, together with $L^{p_c}\subset L^{p_c,\infty}$
and $L^{d,p_c}\subset L^{d,\infty}$, give
$g^*(u)\lesssim\min\{u^{-1/p_c},u^{-1/d}\}$, and the computation in the proof
for $M_{\loc}$ shows that $T$ is bounded from $L^{p_c,1}$ to $L^{q,s}$ for
$p_c<q<d$ and every $1\le s\le\infty$.

\emph{Necessity.} Note that $M_{\loc}f\le|A_1f|+Tf$ holds for the bounded compactly supported
functions used below. Let $q\in[p_c,d)$, so that $(\frac1{p_c},\frac1q)$
lies on $[Q_2,Q_3)$. If $T$ were bounded from $L^{p_c,r}$ to $L^{q,s}$ with
$r>1$, then, by Lemma~\ref{lem:A1}, $M_{\loc}$ would be bounded from
$L^{p_c,r}$ to $L^{q,\max\{r,s\}}\subset L^{q,\infty}$, which contradicts
Lemma~\ref{lem:singular}. If $T$ were bounded from $L^{p_c,1}$ to
$L^{p_c,s}$ with $s<p_c$, then, by Lemma~\ref{lem:A1}, so would
$M_{\loc}$, which contradicts Proposition~\ref{prop:segment}\itm{a} for
$M_{\loc}$.
\end{proof}

Part \itm{c} of Proposition~\ref{prop:segment} is \eqref{eq:Q3char} for
$\Vrho A$ and Corollary~\ref{cor:maximal} for $M_{\loc}$.

\section{Open problems}\label{sec:open}
\begin{enumerate}[label=\textup{(\alph*)},leftmargin=2.5em,itemsep=2pt]
\item\label{prob:source} \emph{The input index at $Q_4$.} By
 Propositions~\ref{prop:Q4sharp} and~\ref{prop:rles}, the estimate
 $T:L^{p_4,r}\to L^{q_4,s}$, with $T=M_{\loc}$ or $T=\Vrho A$, requires
 $s\ge\max\{p_4,r\}$, and for $r=1$ the target $L^{q_4,p_4}$ is attained
 (Theorems~\ref{thm:Q4}\itm{a} and~\ref{thm:planar}\itm{b}). For which
 $1<r\le s$ does the estimate hold? Lemma~\ref{lem:block} alone cannot give
 $r>1$ (Remark~\ref{rem:blockLs}\textup{(iv)}).
\item \emph{Strong type at $Q_4$ for $p_4<\varrho<2$.} For $d\ge3$, is
 $\Vrho A$ of strong type at $Q_4$ in this range? Proposition~\ref{prop:X}
 gives no information here (Remark~\ref{rem:barrier}).
\item \emph{The plane for $\frac52<\varrho\le\frac{14}3$.} For $\varrho\ge3$,
 strong type at $Q_4$ would follow from \eqref{eq:Wr} with some $r<\varrho$
 (Remark~\ref{rem:conditional}). A possible approach is to combine the
 argument of \cite{Lee} with the mixed-norm bilinear cone restriction
 estimates of \cite{LeeVargas}, \cite{Temur} and \cite{Candy}.
\item \emph{Vertices for small $\varrho$.} For small $\varrho$ the type set
 of $\Vrho A$ has further vertices, whose positions depend on $\varrho$
 \cite[Theorems~1.4--1.6]{BORSS}. The estimates there come from the
 restriction $r\le p$ in \cite[Proposition~4.3]{BORSS}, not from a balance
 between growing and decaying estimates, so Lemma~\ref{lem:block} and
 Proposition~\ref{prop:single} do not apply directly, and
 Proposition~\ref{prop:X} requires $\varrho\ge2$. One exception is the
 vertex $(\frac{d-2}{d-1},\frac1{d-1})$ for $\varrho=1$ and $d\ge4$. The
 argument of Proposition~\ref{prop:single}, applied to
 $Sf(x)=\|\partial_t\mathcal Af(x,\cdot)\|_{L^1(\R)}\ge V_1Af(x)$ with the
 bounds $\|SP_jf\|_\infty\lesssim2^j\|f\|_1$ and
 $\|SP_jf\|_2\lesssim2^{-j(d-3)/2}\|f\|_2$, gives
 $V_1A:L^{\frac{d-1}{d-2},1}\to L^{d-1,2}$; we omit the details. Here
 \eqref{eq:Lcube} holds only with $\varepsilon_0=0$, so
 Lemma~\ref{lem:block} does not apply.
\end{enumerate}

\appendix
\section{Proof of Proposition~\ref{prop:single}}\label{app:single}
We follow Bourgain's argument, using the square summability of the pieces
(Lemma~\ref{lem:LPsum}) through the $K$-functional.
\begin{proof}[Proof of Proposition~\ref{prop:single}]
\emph{Step 1: estimates through the $K$-functional.}
Fix $f\in\mathcal S$, and put $\gamma=\{\gamma_j\}_{j\ge 0}$ and $\delta=\{\delta_j\}_{j\ge 0}$, where
\[\gamma_j=M_0\|\widetilde P_jf\|_{p_0},\qquad \delta_j=M_1\|\widetilde P_jf\|_{p_1}. \]
Since $P_jf=P_j(\widetilde P_jf)$, \eqref{eq:TPbounds} applied to
$\widetilde P_jf$ gives
\begin{equation}\label{eq:pieces}
 \|TP_jf\|_{q_0}\le2^{\alpha j}\gamma_j,\qquad
 \|TP_jf\|_{q_1}\le2^{-\beta j}\delta_j.
\end{equation}
By Lemma~\ref{lem:LPsum}, we obtain
$\|\gamma\|_{\ell^2}\lesssim M_0\|f\|_{p_0}$ and
$\|\delta\|_{\ell^2}\lesssim M_1\|f\|_{p_1}$.
For a finite set
$J\subset\{0,1,2,\dots\}$ put $G_J=\sum_{j\in J}|TP_jf|$, and set
$\gamma_j=\delta_j=0$ for $j\notin J$. Let $K(t,G_J)$ be the $K$-functional for the couple
$(L^{q_0}(Y),L^{q_1}(Y))$, defined by
\[
 K(t,G_J)
 =\inf_{\substack{G_J=G_0+G_1\\
                  G_i\in L^{q_i}(Y),\ i=0,1}}
 \Bigl(\|G_0\|_{L^{q_0}(Y)}
       +t\|G_1\|_{L^{q_1}(Y)}\Bigr),
 \qquad t>0.
\]

For $\lambda>0$ (to be chosen later) and $k\in\mathbb Z$, put $t_k=\lambda2^{(\alpha+\beta)k}$. We write
$G_J=\sum_{j\le k}|TP_jf|+\sum_{j>k}|TP_jf|$, estimate the first sum in
$L^{q_0}$ and the second in $L^{q_1}$ by \eqref{eq:pieces}, and use
$t_k^{-\theta}=\lambda^{-\theta}2^{-\alpha k}$ and
$t_k^{1-\theta}=\lambda^{1-\theta}2^{\beta k}$, which follow from
$(\alpha+\beta)\theta=\alpha$. This gives
\[
 t_k^{-\theta}K(t_k,G_J)
 \le \lambda^{-\theta}\sum_{j\le k}2^{-\alpha(k-j)}\gamma_j
    +\lambda^{1-\theta}\sum_{j>k}2^{-\beta(j-k)}\delta_j.
\]
Then Young's inequality for convolutions on $\mathbb Z$ yields
\begin{equation}\label{eq:l2}
 \bigl\|t_k^{-\theta}K(t_k,G_J)\bigr\|_{\ell^2_k}
 \lesssim \lambda^{-\theta}\|\gamma\|_{\ell^2}
          +\lambda^{1-\theta}\|\delta\|_{\ell^2}.
\end{equation}
Since $K(t,G_J)/t$ is nonincreasing, we have
\[
 t^{-\theta}K(t,G_J)\le 2^{(\alpha+\beta)(1-\theta)}t_k^{-\theta}K(t_k,G_J),
 \qquad t_k\le t\le t_{k+1}.
\]
Therefore, using the decomposition
$(0,\infty)=\bigsqcup_{k\in\mathbb Z}[t_k,t_{k+1})$ and \eqref{eq:l2}, we obtain
\[
 \int_0^\infty[t^{-\theta}K(t,G_J)]^2\,\frac{dt}{t}
 \lesssim
       \sum_{k\in\mathbb Z}[t_k^{-\theta}K(t_k,G_J)]^2 \lesssim \lambda^{-2\theta}\|\gamma\|_{\ell^2}^2
          +\lambda^{2(1-\theta)}\|\delta\|_{\ell^2}^2,
\]
uniformly in $\lambda$ and $J$. Since
$(L^{q_0},L^{q_1})_{\theta,2}=L^{q,2}$ with equivalent norms
\cite[Theorem~5.3.1]{BerghLofstrom}, combining the last two estimates
and choosing $\lambda=\|\gamma\|_{\ell^2}/\|\delta\|_{\ell^2}$ gives
\[
 \|G_J\|_{L^{q,2}}
 \lesssim M_0^{1-\theta}M_1^{\theta}\|f\|_{p_0}^{1-\theta}\|f\|_{p_1}^\theta
\]
(if one of the norms vanishes, then $G_J=0$ and the above estimate remains valid). By monotone convergence
and the Fatou property of $L^{q,2}$, the same bound holds for
$G=\sum_{j\ge0}|TP_jf|$.

\emph{Step 2: pointwise domination of $Tf$.} The partial sums
$S_Nf=\sum_{j\le N}P_jf$ converge to $f$ in $\mathcal S$, and
$|T(S_Nf)|\le\sum_{j\le N}|TP_jf|\le G$. By the continuity
assumption and $\sigma$-finiteness, a subsequence of $T(S_Nf)$
converges to $Tf$ almost everywhere, so $|Tf|\le G$ almost
everywhere. Together with Step 1, this proves
\eqref{eq:singleproduct} for $f\in\mathcal S$.

\emph{Step 3: extension to $L^{p,1}$.}
By a standard density argument, \eqref{eq:singleproduct} extends $T$ to
$L^{p_0}\cap L^{p_1}$ and gives
$\|Th\|_{L^{q,2}}\lesssim
M_0^{1-\theta}M_1^\theta|E|^{1/p}$
whenever $|h|\le\ind_E$ and $|E|<\infty$.
The extension to $L^{p,1}$ and its uniqueness
then follow as in the proof of Lemma~\ref{lem:block},
using the equivalent Banach lattice norm \eqref{eq:banachnorm} on $L^{q,2}$.
\end{proof}

\begin{remark}\label{rem:single2}
For the variant with $1<p_0,p_1<\infty$ and $L^{q,s}$,
$s=\max\{2,p_0,p_1\}$, stated after Proposition~\ref{prop:single}, only
Step~1 changes. Lemma~\ref{lem:LPsum}
with $\tau=p_0,p_1$ and the inclusions $\ell^{\max\{2,\tau\}}\subset\ell^s$
give $\|\gamma\|_{\ell^s}\lesssim
M_0\|f\|_{p_0}$ and $\|\delta\|_{\ell^s}\lesssim M_1\|f\|_{p_1}$. Moreover,
$\ell^2_k$ is replaced by $\ell^s_k$, and
$(L^{q_0},L^{q_1})_{\theta,s}=L^{q,s}$ \cite[Theorem~5.3.1]{BerghLofstrom}.
Step~3 is unchanged, since $L^{q,s}$ has an equivalent Banach lattice norm
for $q>1$ and $s\ge1$.
\end{remark}

\section{Sharpness of Proposition~\ref{prop:single} and Lemma~\ref{lem:block}}\label{app:sharp}
We prove the sharpness by an explicit example: a linear operator whose
Littlewood--Paley pieces are of rank one and map onto multiples of
indicators of disjoint sets at different scales, which satisfies the
hypotheses of Proposition~\ref{prop:single}, and those of
Lemma~\ref{lem:block} with $\varepsilon_0=0$, but not the stronger conclusions.
We first show that the output index $2$ in Proposition~\ref{prop:single}
cannot be lowered (Proposition~\ref{app:prop:sharp}), even when the two
bounds are those satisfied by $M_{\loc}$ at $Q_3$, and then, with the same
exponents, that the condition $\varepsilon_0>0$ in Lemma~\ref{lem:block}
cannot be dropped. For $0<s<1$ we use
\eqref{eq:lorentz} to define the Lorentz quasi-norm of $L^{q,s}$.

\begin{proposition}\label{app:prop:sharp}
Let $d\ge1$, $1<p_0,p_1\le2$, $1<q_0,q_1<\infty$ with $q_0\ne q_1$,
and $\alpha,\beta>0$, and define $\theta,p,q$ by \eqref{eq:exponents}.
There exist a Littlewood--Paley partition $(P_j)$ as in Section~\ref{sec:lemma}, a linear operator
$T$ on $L^{p_0}(\R^d)+L^{p_1}(\R^d)$ with $Tf_k\to Tf$ in measure on sets of
finite measure whenever $f_k\to f$ in $\mathcal S$, and constants
$M_0,M_1$ such that \eqref{eq:TPbounds} holds, together with
Schwartz functions $f_N$, $N\ge1$, satisfying
\begin{equation}\label{app:eq:ratio}
 \|f_N\|_{L^{p,1}}\lesssim\sqrt N,\qquad
 \|Tf_N\|_{L^{q,s}}
 \gtrsim_s N^{1/s}\quad (0<s<\infty).
\end{equation}
Consequently, for every $0<s<2$,
\[
 \frac{\|Tf_N\|_{L^{q,s}}}{\|f_N\|_{L^{p,1}}}
 \gtrsim_s N^{1/s-1/2}\longrightarrow\infty,
\]
so the index $2$ in Proposition~\ref{prop:single} cannot be lowered, even
for linear $T$.
\end{proposition}

\begin{proof}
\emph{Step 1: $T$ and $P_j$.}
Let $\chi\in C_c^\infty(\R^d)$ be radial and radially nonincreasing,
with $\chi(\xi)=1$ for $|\xi|\le1$ and $\chi(\xi)=0$ for
$|\xi|\ge4/3$. Put $\psi_0=\chi$ and $\psi=\chi-\chi(2\,\cdot)$, so
that $\psi_j=\psi(2^{-j}\cdot)\ge0$ and $\psi_j=1$ on
$\{(2/3)2^j\le|\xi|\le2^j\}$, $j\ge1$. Let $P_j=\psi_j(D)$ for $j\ge0$.

Fix $\phi\in\mathcal S(\R^d)$ with
$\supp\widehat\phi\subset B(0,1/100)$ and
$\|\phi\|_2=1$. For $j\ge1$, put
\[
 \phi_j(x)=e^{2\pi i\xi_j\cdot x}\phi(x),\qquad \xi_j=\frac34\,2^j e_1.
\]
The Fourier supports of the $\phi_j$ are pairwise disjoint and lie in
the sets where $\psi_j=1$. Hence
\begin{equation}\label{app:eq:diagonal}
 P_k\phi_j=\delta_{kj}\phi_j\quad(k\ge0,\ j\ge1),\qquad
 \langle\phi_j,\phi_k\rangle=\delta_{jk}.
\end{equation}

Put
\[
 m_j=\Lambda^j,\qquad \Lambda=2^{-(\alpha+\beta)/\varpi},
\]
where $\varpi=\frac1{q_1}-\frac1{q_0}\ne0$, so that $\Lambda\ne1$.
Choose pairwise disjoint measurable sets $F_j\subset\R^d$ with
$|F_j|=m_j$, and define
\begin{equation}\label{app:eq:operators}
 Tf=\sum_{j\ge1}\langle f,\phi_j\rangle h_j,
\end{equation}
where $h_j=m_j^{-1/q}\ind_{F_j}$.
At each point at most one summand is nonzero, and each pairing is
defined on $L^{p_0}+L^{p_1}$ because
$\phi_j\in L^{p_0'}\cap L^{p_1'}$. If $f_\ell\to f$ in $\mathcal S$,
then $Tf_\ell\to Tf$ pointwise. Since $P_j$ is self-adjoint,
\eqref{app:eq:diagonal} gives
\begin{equation}\label{app:eq:onepiece}
 TP_jf=\langle f,\phi_j\rangle h_j\quad(j\ge1),\qquad TP_0f=0.
\end{equation}
Using $1/q=1/q_0+\theta\varpi$, we have
\[
 \|h_j\|_{q_0}=m_j^{-\theta\varpi}=2^{\alpha j},\qquad
 \|h_j\|_{q_1}=m_j^{(1-\theta)\varpi}=2^{-\beta j}.
\]
Then H\"older's inequality
gives \eqref{eq:TPbounds} with $M_i=\|\phi\|_{p_i'}$ for $i=0,1$.

\emph{Step 2: $f_N$ and $Tf_N$.} Let $f_N=\sum_{j=1}^N\phi_j$. By
\eqref{app:eq:diagonal},
$\bigl(\sum_k|P_kf_N|^2\bigr)^{1/2}=\sqrt N|\phi|$, so the
Littlewood--Paley theorem \cite[Chapter~IV]{SteinSI} gives
\begin{equation}\label{app:eq:inputLp}
 \|f_N\|_\tau\sim_\tau\sqrt N\,\|\phi\|_\tau,\qquad 1<\tau<\infty.
\end{equation}
Choose $1<\tau_-<p<\tau_+<\infty$ and $0<\mu<1$ with
$1/p=(1-\mu)/\tau_-+\mu/\tau_+$. Integrating $f_N^*(u)\le\min\{u^{-1/\tau_-}\|f_N\|_{\tau_-},u^{-1/\tau_+}\|f_N\|_{\tau_+}\}$
against $u^{1/p}\,du/u$ gives
\[
 \|f_N\|_{L^{p,1}}\lesssim\|f_N\|_{\tau_-}^{1-\mu}\|f_N\|_{\tau_+}^{\mu}\lesssim \sqrt N.
\]

By \eqref{app:eq:diagonal},
$Tf_N=\sum_{j=1}^Nh_j$. Since
$Tf_N\ge m_j^{-1/q}$ on $F_j$, we have $(Tf_N)^*(u)\ge m_j^{-1/q}$ for
$0<u<m_j$. Let
$\lambda_0=\min\{\Lambda,\Lambda^{-1}\}\in(0,1)$. Since the intervals
$(\lambda_0m_j,m_j)$ are pairwise disjoint, we obtain
\[
 \|Tf_N\|_{L^{q,s}}^s
 \ge\sum_{j=1}^N\int_{\lambda_0m_j}^{m_j}
                       (u/m_j)^{s/q}\,\frac{du}{u}
 =N\frac qs\bigl(1-\lambda_0^{s/q}\bigr).
\]
This proves \eqref{app:eq:ratio}.
\end{proof}

We now take $d\ge3$, $(p_0,p_1)=(\frac{2d}{2d-1},\frac{2d}{2d-3})$,
$(q_0,q_1)=(2d,\frac{2d}3)$ and $\alpha=\beta=\frac12$, so that
$(p,q)=(p_c,d)$ and $Tf=\sum_{j\ge1}\langle f,\phi_j\rangle2^j\ind_{F_j}$ with
$|F_j|=2^{-dj}$. The pieces satisfy
\[
 \|TP_jf\|_\infty\le\|\phi\|_\infty2^j\|f\|_1,\qquad
 \|TP_jf\|_2\le2^{-j(d-2)/2}\|f\|_2,
\]
which are also the elementary bounds for $M_{\loc}P_j$ (see, for example,
\cite[(1.8) and (1.9)]{Lee}). For $M_{\loc}$, interpolation between them,
after linearizing the supremum in $t$, gives \eqref{eq:TPbounds}, and
Proposition~\ref{prop:single} gives $L^{p_c,1}\to L^{d,2}$. By
Proposition~\ref{app:prop:sharp}, these two bounds alone do not give
$L^{p_c,1}\to L^{d,s}$ for any $s<2$,
although $M_{\loc}$ is bounded from $L^{p_c,1}$ to $L^{d,p_c}$ by
Corollary~\ref{cor:maximal}. The same applies to any two of the bounds
\eqref{eq:var:line} with $0<\eta\le1$.

The same operator shows that the condition $\varepsilon_0>0$ in
Lemma~\ref{lem:block} cannot be dropped. Let $T_j=TP_j$ and $X=\mathbb C$.
Since $\widetilde P_j\phi_j=\phi_j$, we have
$T_jf=\langle\widetilde P_jf,\phi_j\rangle2^j\ind_{F_j}$, and H\"older's
inequality gives \hyp{I} with $a=\frac{2d}{2d-3}$, $\tilde q=\frac{2d}3$ and
$\delta_0=\frac12$. The first bound above gives \eqref{eq:Lcube}, and hence
\eqref{eq:Linfty}, with $\varepsilon_0=0$, since $\|b\|_1\le|R|$ for
$|b|\le\ind_R$. By
\eqref{eq:blockexp}, these exponents give $(p,q)=(p_c,d)$, so the conclusion
of the lemma would be $L^{p_c,1}\to L^{d,p_c}$ with $p_c<2$, which fails by
Proposition~\ref{app:prop:sharp}.

\section*{Acknowledgments}
Sanghyuk Lee, Seunghwan Lee and Shuijiang Zhao were supported by the
National Research Foundation of Korea under Grant No.~RS-2024-00342160.
Feng Zhang was supported by the National Research Foundation of Korea under
Grant No.~RS-2024-00339824.

Some of the ideas were tested and extended with the help of ChatGPT
(OpenAI). Claude (Anthropic) was used mainly to check calculations and to
draft and revise the manuscript. All arguments were verified by the authors,
who take full responsibility for the mathematical content and the final
manuscript.

\end{document}